\pdfoutput=1
\documentclass[11pt,a4paper]{amsart}
\usepackage[T1]{fontenc}
\usepackage[utf8]{inputenc}
\usepackage{amsmath,amssymb,amsthm,mathtools}
\usepackage[margin=1.15in]{geometry}
\usepackage[colorlinks=true,linkcolor=blue,citecolor=blue,urlcolor=blue]{hyperref}
\usepackage{graphicx}
\usepackage[shortlabels]{enumitem}
\usepackage[capitalise,noabbrev]{cleveref}
\usepackage{tikz}
\usetikzlibrary{arrows.meta}

\definecolor{surfacecolour}{RGB}{213,94,0}
\definecolor{dpathcolour}{RGB}{0,114,178}
\tikzset{
  closedcell/.style={black},
  hillcell/.style={black!18},
  surfacecell/.style={surfacecolour},
  ancestorbox/.style={black!12},
  ancestorboxframe/.style={black, line width=0.6pt},
  cellgrid/.style={black!25, line width=0.1pt},
  panelframe/.style={black, line width=0.3pt},
  dpathcasing/.style={white, line width=1.9pt, line join=round, line cap=round},
  dpath/.style={dpathcolour, line width=0.8pt, line join=round, line cap=round},
  keptmoves/.style={dpathcolour, line width=1.9pt, line join=round, line cap=round},
  jump/.style={surfacecolour, line width=1.3pt, dash pattern=on 3pt off 2pt,
    -{Stealth[length=5pt,width=4.5pt]}},
  leader/.style={black, line width=0.4pt},
  dimline/.style={black, line width=0.4pt,
    {Stealth[length=3pt,width=3pt]}-{Stealth[length=3pt,width=3pt]}},
  extline/.style={black, line width=0.3pt, dash pattern=on 1.2pt off 1.2pt},
}
\newcommand{\figleader}[2]{\draw[white,line width=1.6pt] #1 -- #2;\draw[leader] #1 -- #2;}
\input{figures/hills_d1.tikz}
\newcommand{\jumpsPicture}{%
  \fill[ancestorbox] (2,0.5) rectangle (22,6.5);
  \fill[ancestorbox] (26,0.5) rectangle (34,3.5);
  \fill[closedcell] (4,-0.5) rectangle (5,0.5);
  \fill[closedcell] (4,0.5) rectangle (5,1.5);
  \fill[closedcell] (4,1.5) rectangle (5,2.5);
  \fill[closedcell] (4,2.5) rectangle (5,3.5);
  \fill[closedcell] (5,2.5) rectangle (6,3.5);
  \fill[closedcell] (5,3.5) rectangle (6,4.5);
  \fill[closedcell] (5,4.5) rectangle (6,5.5);
  \fill[closedcell] (7,3.5) rectangle (8,4.5);
  \fill[closedcell] (7,4.5) rectangle (8,5.5);
  \fill[closedcell] (7,5.5) rectangle (8,6.5);
  \fill[closedcell] (7,6.5) rectangle (8,7.5);
  \fill[closedcell] (7,7.5) rectangle (8,8.5);
  \fill[closedcell] (10,5.5) rectangle (11,6.5);
  \fill[closedcell] (13,3.5) rectangle (14,4.5);
  \fill[closedcell] (13,4.5) rectangle (14,5.5);
  \fill[closedcell] (16,2.5) rectangle (17,3.5);
  \fill[closedcell] (16,3.5) rectangle (17,4.5);
  \fill[closedcell] (16,4.5) rectangle (17,5.5);
  \fill[closedcell] (16,5.5) rectangle (17,6.5);
  \fill[closedcell] (19,3.5) rectangle (20,4.5);
  \fill[closedcell] (19,4.5) rectangle (20,5.5);
  \fill[closedcell] (23,1.5) rectangle (24,2.5);
  \fill[closedcell] (23,2.5) rectangle (24,3.5);
  \fill[closedcell] (26,0.5) rectangle (27,1.5);
  \fill[closedcell] (26,1.5) rectangle (27,2.5);
  \fill[closedcell] (26,2.5) rectangle (27,3.5);
  \fill[closedcell] (27,2.5) rectangle (28,3.5);
  \fill[closedcell] (29,1.5) rectangle (30,2.5);
  \fill[closedcell] (29,2.5) rectangle (30,3.5);
  \foreach \x in {1,...,35} \draw[cellgrid] (\x,-0.5) -- (\x,8.5);
  \foreach \y in {0.5,...,7.5} \draw[cellgrid] (0,\y) -- (36,\y);
  \draw[panelframe] (0,-0.5) rectangle (36,8.5);
  \draw[ancestorboxframe] (2,0.5) rectangle (22,6.5);
  \draw[ancestorboxframe] (26,0.5) rectangle (34,3.5);
  \draw[dpathcasing] (4.5,0) -- (4.5,1) -- (4.5,2) -- (4.5,3) -- (5.5,2) -- (5.5,3) -- (5.5,4) -- (5.5,5) -- (6.5,4) -- (7.5,3) -- (7.5,4) -- (7.5,5) -- (7.5,6) -- (7.5,7) -- (7.5,8) -- (8.5,7) -- (9.5,6) -- (10.5,5) -- (10.5,6) -- (11.5,5) -- (12.5,4) -- (13.5,3) -- (13.5,4) -- (13.5,5) -- (14.5,4) -- (15.5,3) -- (16.5,2) -- (16.5,3) -- (16.5,4) -- (16.5,5) -- (16.5,6) -- (17.5,5) -- (18.5,4) -- (19.5,3) -- (19.5,4) -- (19.5,5) -- (20.5,4) -- (21.5,3) -- (22.5,2) -- (23.5,1) -- (23.5,2) -- (23.5,3) -- (24.5,2) -- (25.5,1) -- (26.5,0) -- (26.5,1) -- (26.5,2) -- (26.5,3) -- (27.5,2) -- (27.5,3) -- (28.5,2) -- (29.5,1) -- (29.5,2) -- (29.5,3) -- (30.5,2) -- (31.5,1) -- (32.5,0);
  \draw[dpath] (4.5,0) -- (4.5,1) -- (4.5,2) -- (4.5,3) -- (5.5,2) -- (5.5,3) -- (5.5,4) -- (5.5,5) -- (6.5,4) -- (7.5,3) -- (7.5,4) -- (7.5,5) -- (7.5,6) -- (7.5,7) -- (7.5,8) -- (8.5,7) -- (9.5,6) -- (10.5,5) -- (10.5,6) -- (11.5,5) -- (12.5,4) -- (13.5,3) -- (13.5,4) -- (13.5,5) -- (14.5,4) -- (15.5,3) -- (16.5,2) -- (16.5,3) -- (16.5,4) -- (16.5,5) -- (16.5,6) -- (17.5,5) -- (18.5,4) -- (19.5,3) -- (19.5,4) -- (19.5,5) -- (20.5,4) -- (21.5,3) -- (22.5,2) -- (23.5,1) -- (23.5,2) -- (23.5,3) -- (24.5,2) -- (25.5,1) -- (26.5,0) -- (26.5,1) -- (26.5,2) -- (26.5,3) -- (27.5,2) -- (27.5,3) -- (28.5,2) -- (29.5,1) -- (29.5,2) -- (29.5,3) -- (30.5,2) -- (31.5,1) -- (32.5,0);
  \draw[keptmoves] (19.5,5) -- (20.5,4) -- (21.5,3) -- (22.5,2) -- (23.5,1);
  \draw[keptmoves] (23.5,3) -- (24.5,2) -- (25.5,1) -- (26.5,0);
  \draw[keptmoves] (29.5,3) -- (30.5,2) -- (31.5,1) -- (32.5,0);
  \draw[jump] (4.5,0) -- (19.5,5);
  \draw[jump] (23.5,1) -- (23.5,2);
  \draw[jump] (23.5,2) -- (23.5,3);
  \draw[jump] (26.5,0) -- (29.5,3);
  \fill[dpathcolour] (4.5,0) circle[radius=0.22];
}

\newcommand{\Z}{\mathbb Z}
\newcommand{\R}{\mathbb R}
\newcommand{\Prob}{\mathbb P}
\newcommand{\E}{\mathbb E}
\newcommand{\LL}{\mathbb L}
\newcommand{\rad}{\operatorname{rad}}
\newcommand{\Est}{E_{\mathrm{st}}}
\newcommand{\cG}{\mathcal G}
\newcommand{\cT}{\mathcal T}
\newcommand{\cO}{\mathcal O}
\newcommand{\cM}{\mathcal M}
\newcommand{\Dsub}{D^{\mathrm{sub}}}

\newtheorem{theorem}{Theorem}[section]
\newtheorem{lemma}[theorem]{Lemma}
\newtheorem{proposition}[theorem]{Proposition}

\theoremstyle{definition}
\newtheorem{definition}[theorem]{Definition}
\theoremstyle{remark}
\newtheorem{remark}[theorem]{Remark}

\AddToHook{env/lemma/begin}{\crefalias{theorem}{lemma}}
\AddToHook{env/proposition/begin}{\crefalias{theorem}{proposition}}
\AddToHook{env/corollary/begin}{\crefalias{theorem}{corollary}}
\AddToHook{env/definition/begin}{\crefalias{theorem}{definition}}
\AddToHook{env/remark/begin}{\crefalias{theorem}{remark}}

\begin{document}

\title[The Lipschitz surface for Poisson random walks]{The Lipschitz surface for Poisson random
walks: existence in every dimension and the size of the hills}

\author{Peter Gracar}
\address{School of Mathematics, University of Leeds}
\email{p.gracar@leeds.ac.uk}

\subjclass[2020]{Primary 60G55; secondary 60K35}
\keywords{Multi-scale percolation, Lipschitz surface, Poisson random walks}

\begin{abstract}
Consider a Poisson system of independent random walks on a uniformly elliptic conductance graph
over $\Z^d$, and an increasing local event attached to the cells of a space-time tessellation.
We prove for every $d\ge1$ that, if the event is likely enough and a bound on the displacement
of the particles holds, then there is a two-sided Lipschitz surface of cells on which the event
holds. For large $r$, we bound the probability that a hill in the construction of the surface
has radius at least $r$, and the probability that the surface does not surround the origin at
distance $r$, by $\exp\{-\sqrt r/(\log r)^C\}$ for $d=1$, by $\exp\{-r/(\log r)^C\}$ for $d=2$
and by $\exp\{-r/C\}$ for $d\ge3$, and an example shows that the powers of $r$ cannot be
improved. For $d\ge2$ the existence of the surface was proved by Gracar and Stauffer, by a count
of paths of cells of different scales. An estimate in that count fails for $d=1$, where the
result has also been used. We give a different count, which works at a single scale and in every
dimension, so that the result holds for $d=1$ as well. The proof of Gracar and Stauffer also
uses a bound on the displacement of the particles which does not follow from the stated
assumptions. We show by an example that the stated assumptions are not sufficient, for events
that are increasing under the addition of particles with their whole trajectories, and we
therefore state the bound as an assumption. It holds in the applications of the result so far.

\end{abstract}

\maketitle

\section{Introduction and results}

\subsection{Background}
\label{sec:background}

Consider a Poisson point process of particles on $\Z^d$ which move as independent random walks
on a uniformly elliptic conductance graph. Questions about such a system, for example whether an
infection spreads among the particles, are difficult because of the
dependences that arise over time. Although the particles move independently of one another, a
region that is empty of particles is likely to remain empty for a long time. Such dependences
are usually controlled by a multi-scale argument, which is quite involved and has to be tailored
to the question. For Poisson systems of random walks this approach goes back to Kesten and
Sidoravicius, who studied the spread of an infection among the particles. They showed that an
infection without recovery spreads linearly in time \cite{KS05} and has a limiting shape
\cite{KS08}, and that for an infection with recovery there is a phase transition between
extinction and survival \cite{KS06}. Related questions have since been studied, by multi-scale
arguments and by other methods. Examples are the detection of a target by particles which move
as Brownian motions \cite{PSSS13,S15} and a random walk in an environment of random walks
\cite{HdHSdST15}. Infections have also been studied among particles which move at different
speeds, with a drift or as a zero-range process \cite{DS23,BS22,BT20,BHO26}, and multi-scale
arguments are also used for growth processes with aggregation or competition
\cite{SS19,FS24}.

\begin{figure}[t]
\centering
\includegraphics[width=0.8\linewidth]{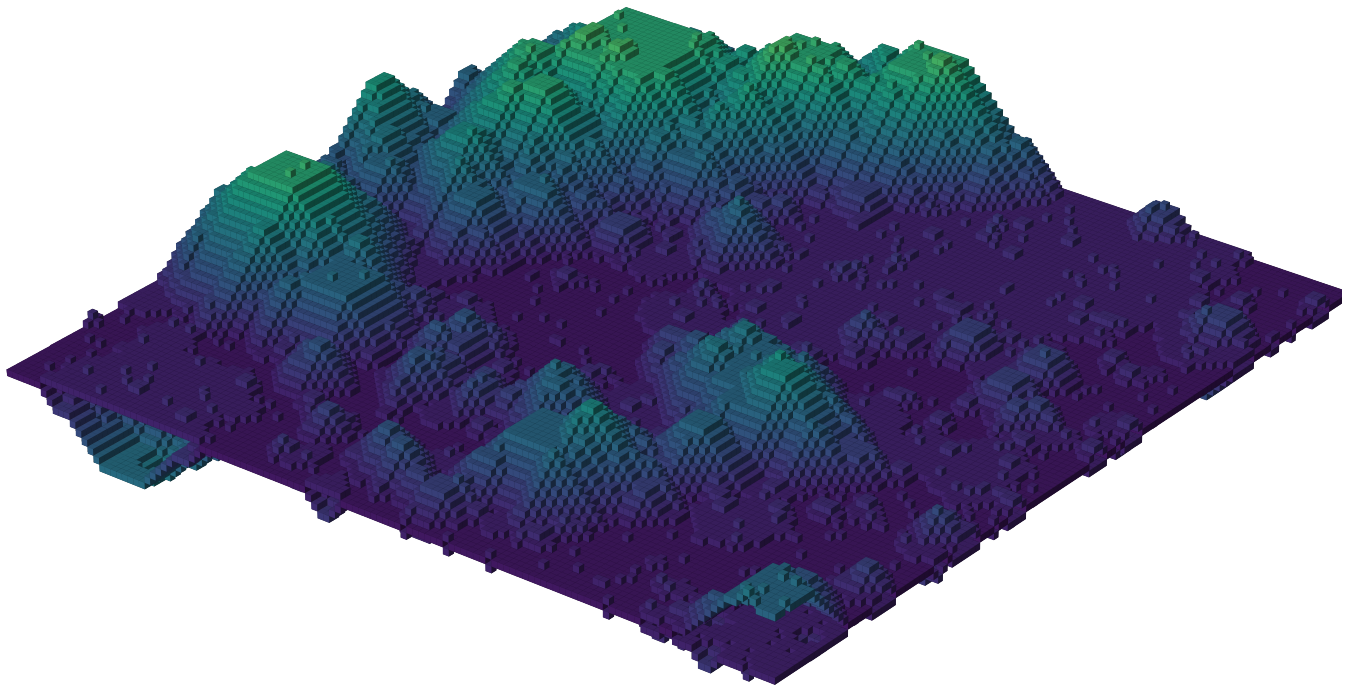}
\caption{A two-sided Lipschitz surface over a two-dimensional base, as for $d=2$. Over every
base $b$ the surface contains the two cells at the heights $F_+(b)\ge0$ and $F_-(b)\le0$, which
are coloured according to their distance from height $0$. Where no hill is present, the two
sheets meet at height $0$.}
\label{fig:surface}
\end{figure}

In \cite{GS19b} a framework was developed in which the multi-scale argument is
carried out once. Space and time are tessellated into cells, where a cell consists of a cube of
side length $\ell$ and a time interval of length $\beta$, and to each cell $(i,\tau)$ an event
$\Est(i,\tau)$ is attached. The event is increasing, in the sense that it is preserved when
particles are added, and it depends only on the particles near the cell. We say that a cell is
good if its event holds, and bad otherwise. The main result, \cite[Theorem 2.1]{GS19b}, states
that if the expected number of particles in a cube of the tessellation is large enough and the
events are likely enough, then there is almost surely a two-sided Lipschitz surface of good
cells. To define it, one of the spatial coordinates of a cell is called its height, and the
remaining coordinates, including the time coordinate, form its base. Roughly, the surface
consists of two sheets of good cells, one at non-negative and one at non-positive heights. Each
sheet contains exactly one cell with any given base, and the height of this cell changes by at
most one between neighbouring bases; see \cref{fig:surface} for an example and
\cref{sec:setting} for the definition. Since the time
coordinate belongs to the base, the surface is present at all times. For example, if the events
are chosen such that an infection in a good cell is passed on to the cells around it, then by
the Lipschitz property the infection spreads along the surface. This allows one to study questions
about such particle systems by choosing a suitable event, without carrying out a multi-scale
argument each time. The framework has been applied to the time until information has spread to
all particles on a torus \cite{GS18}, to the speed of an infection among random walks on random
conductances, with and without recovery \cite{GS19a}, and to the local and global survival of
an infection with recovery \cite{BS23}. A related construction for random walks on fractal
graphs is given in \cite{DGG26}.

In this paper we prove the existence of the surface in every dimension $d\ge1$, together with
bounds on the size of its hills. The surface is constructed from so-called hills. Roughly, the
hill of a bad cell of height $0$ consists of the cells that can be reached from it by paths of a
certain kind, and the surface exists if large hills are unlikely enough; see \cref{sec:setting}.
Our first result, \cref{thm:main}, states that for large $r$ the probability that a hill has
radius at least $r$ is at most $\exp\{-\sqrt r/(\log r)^C\}$ for $d=1$, at most
$\exp\{-r/(\log r)^C\}$ for $d=2$ and at most $\exp\{-r/C\}$ for $d\ge3$. Our second result,
\cref{thm:surround}, gives the same bounds for the probability that the surface does not
surround the origin at distance $r$. In \cref{sec:lower} we show by an example that the powers
of $r$ in these bounds cannot be improved in any dimension. For $d\ge2$ the existence of the
surface is the result of \cite{GS19b}, and our bounds are of the same order in $r$ as the bounds
there. For $d=1$ the result was used in \cite{BS23}, under the assumption that the proof of
\cite{GS19b} applies in this case as well. We show that the result is indeed correct for $d=1$,
although it does not follow from the proof of \cite{GS19b}. Moreover, the proof of \cite{GS19b}
uses a bound on the displacement of the particles which is not among the stated assumptions. We
state this bound as an assumption, and we check that it holds in the applications of the result
so far. We now explain these two points.

The theorem is stated in \cite{GS19b} for $d\ge2$. In \cite{BS23} it is used for $d=1$ as well,
and \cite[Remark 2.4]{BS23} states that the proof of \cite{GS19b} also applies in that case. The
proof, however, uses the dimension in one step, which we now describe. The proof considers cells
of all scales $k=1,2,\dots$, where the cells of scale $1$ are the cells of the tessellation and
the cells of scale $k$ are larger boxes in space and time, whose spatial side length $\ell_k$
grows faster than exponentially in $k$. Roughly, a cell of scale $k\ge2$ is called multi-scale
bad if some part of it contains too few particles, although this is not the case for the cell of
scale $k+1$ around it. The probability of this is at most $\exp\{-c\psi_k\}$ for a constant $c$,
where the \emph{weight} $\psi_k$ is of the order of the expected number of particles in a cube
of scale $k-1$, up to a power of $k$. The existence of the surface is reduced to the statement
that long paths of multi-scale bad cells, whose cells may have different scales, are unlikely.
For this, the number of such paths is compared with the probability of a single path. The count
of the paths in \cite[Lemma 5.5]{GS19b} ends with the estimate \cite[(32)]{GS19b}, which states
that for a path of $z$ cells with scales $k_1,\dots,k_z$
\begin{equation}
\label{eq:est32}
  \tilde C\,\log\Big(\frac1z\sum_{j=1}^{z-1}H_{k_j}\Big)\ \le\ \frac1z\sum_{j=1}^{z}\psi_{k_j}
\end{equation}
for a constant $\tilde C$. Here $H_k$ is, up to a constant factor, the side length of the
so-called extended support of a cell of scale $k$, measured in cells of scale $1$. The extended
support is a cube around the cell whose side length is of order $\ell_{k+1}$. In words, the logarithm of the average size of the cells of the path, which determines the
number of paths, has to be at most the average weight of the cells. In \cite{GS19b} the estimate
is deduced from the inequality $H_k\le\psi_k$ for all $k$. For $d\ge2$ this inequality can be
arranged, since $\psi_k$ grows like $\ell_{k-1}^d$ and $H_k$ grows like $\ell_{k-1}$, in both
cases up to a power of $k$. For $d=1$ the ratio $\psi_k/H_k$ tends to $0$ as $k\to\infty$, and
the estimate \eqref{eq:est32} itself fails. To see this, consider a path with one cell of a
large scale $K$ and many cells of scale $2$. If the number of the cells of scale $2$ is of order
$\psi_K/\psi_2$, then the average weight on the right-hand side is at most $2\psi_2$, whereas
the average size on the left-hand side tends to infinity as $K\to\infty$. We give the
computation in \cref{rem:est32}. This is analogous to the situation of
\cite[Remark 5.2]{GS19b}, in which the height is the time coordinate and $d=2$, and in which the
number of paths exceeds the bound of the lemma. Hence the proof of \cite{GS19b} does not cover
the case $d=1$.

The second point concerns every dimension. The assumption of the theorem on the
events is formulated for particles which stay close to their starting points. More precisely,
it requires that the event of a cell is likely if every particle is conditioned to remain, in
every coordinate, within distance $w\ell/2$ of its starting point during a time $\eta\beta$,
where $w$ and $\eta$ are parameters. The proof compares these conditioned particles with the particles of the
system, and for this it needs that a random walk satisfies the condition with probability close
to $1$. In \cite{GS19b} this is obtained from the assumption that $w$ is large compared with
$\sqrt{\eta\beta}/\ell$, by a bound on the time at which a random walk leaves a cube,
\cite[Lemma 5.2]{GS19b}. The bound has the same form as for Brownian motion. For a random walk
it holds only if the time is not too short compared with the side length of the cube, that is,
if $\eta\beta>cw\ell$ for a constant $c$, and this condition is not among the assumptions of
\cite[Theorem 2.1]{GS19b}. In the applications of the theorem so far \cite{GS18,GS19a,BS23} the
ratio $\beta/\ell^2$ is fixed and $\ell$ is large, or can be taken large, so that the condition
holds there and these applications are not affected; see the end of \cref{sec:results}. The
stated assumptions alone are not sufficient, however. In \cref{sec:example} we give, for every $d\ge2$, an example in which all
assumptions of \cite[Theorem 2.1]{GS19b} hold and no Lipschitz surface exists, and an example
for $d=1$ in which the analogous assumptions hold. In these examples $w\ell=1$, so a particle
satisfies the condition only if it does not jump at all, and $\beta$ is so small that the
assumption on $w$ holds nevertheless. The event of the examples is increasing in the sense that
it is preserved when particles are added with their whole trajectories, which is the sense in
which we read the definition of \cite{GS19b}; see \cref{sec:setting}. It is not a function of
the numbers of particles at the sites, and we make no assertion about events that are monotone
in these numbers.

The assumption on the displacement that we add is \eqref{eq:conf} below. In the proofs we
replace the count of paths in \cite{GS19b} by a different count, which holds for every $d\ge1$.
In \cite{GS19b} the paths consist of cells of different scales.
Here we show that a long path in the construction of the surface gives a family of multi-scale
bad cells of one and the same scale whose total size is comparable with the length of the path,
and we count only such families. We explain the idea in \cref{sec:idea}, after the statement of
the results.

The count needs a bound on the probability that several cells of the same scale are bad in the
multi-scale sense. In \cite[Lemmas 5.3 and 5.4]{GS19b} a bound of this kind is proved for cells
of different scales. Since we need it only for cells of one scale, we can work with simpler
multi-scale events, and we give a short proof in \cref{sec:prelim}. Apart from the setting and
the multi-scale tessellation, the paper then uses from \cite{GS19b} only the construction of the
surface in \cite[Section 3]{GS19b} and the exit estimate \cite[Lemma 5.2]{GS19b}.

\subsection{Setting}
\label{sec:setting}

We now describe the setting. It is the setting of \cite{GS19b}, and we use the notation of that
paper. Let $d\ge1$ and
let $(\mu_{x,y})$ be conductances on the nearest-neighbour edges of $\Z^d$ which satisfy
$\mu_{x,y}=\mu_{y,x}\in[C_M^{-1},C_M]$ for a constant $C_M\ge1$. We write
$\mu_x=\sum_{y\sim x}\mu_{x,y}$. The \emph{random walk} on the weighted graph is the
continuous-time Markov chain that jumps from $x$ to a neighbour $y$ at rate $\mu_{x,y}/\mu_x$; we
denote it by $(X_s)_{s\ge0}$ and its law when started at $x$ by $\Prob_x$. At time $0$ the
particles form a Poisson point process of intensity $\lambda(x)=\lambda_0\mu_x$, and they perform
independent random walks. This system is stationary, and we consider it for all times
$t\in\R$. In \cite{GS19b} the conductances are random. Here they are fixed, and all constants
depend on them only through $d$ and $C_M$, so that the results can be applied conditionally on
the conductances.

We tessellate $\Z^d$ into cubes of side length $\ell\ge1$ and time into intervals of length
$\beta>0$, and we fix an integer $\eta\ge1$. The \emph{cell} $(i,\tau)\in\Z^d\times\Z$ is the
product of the cube $\prod_{j}[i_j\ell,(i_j+1)\ell]$ and the interval
$[\tau\beta,(\tau+1)\beta]$, and the \emph{super-cell} $(i,\tau)$ is the product of the
super-cube $\prod_j[(i_j-\eta)\ell,(i_j+\eta+1)\ell]$ and the super-interval
$[\tau\beta,(\tau+\eta)\beta]$. For each cell let $\Est(i,\tau)$ be an event which is increasing
and restricted to the super-cell $(i,\tau)$ in the sense of \cite[Section 2]{GS19b}. That is,
$\Est(i,\tau)$ is determined by the trajectories during the super-interval of the particles that
are in the super-cube at time $\tau\beta$, it does not depend on how the particles are labelled,
and if it holds for a family of particles then it holds for every family that is obtained from
it by adding particles with their whole trajectories. This is the sense in which we read the
definition of an increasing event in \cite{GS19b}, and in which it is used in the proofs there.
In particular, the event may follow individual particles over time, as do the event of
\cite[(4.3)]{BS23} and the event in \cref{sec:example}. We say that the cell $(i,\tau)$ is
\emph{bad} if
$\Est(i,\tau)$ does not hold, and \emph{good} otherwise.

We write $Q_z=[-z/2,z/2]^d$, and we say that a particle has displacement inside $Q_z$ during
$[t_0,t_1]$ if the difference of its positions at the times $s$ and $t_0$ is in $Q_z$ for all
$s\in[t_0,t_1]$. Let $\varepsilon\in(0,1)$ and $w>0$. For a cell $(i,\tau)$ we denote by
$\nu_{i,\tau}$ the probability associated to $\Est(i,\tau)$ as in
\cite[Definition 2.3]{GS19b}. That is, $\nu_{i,\tau}$ is the probability that $\Est(i,\tau)$
holds if, at time $\tau\beta$, the particles in the super-cube form a Poisson point process of
intensity $(1-\varepsilon)\lambda$ and they move during the super-interval as independent random
walks conditioned to have displacement inside $Q_{w\ell}$. In \cite{GS19b} the events are assumed
to be invariant under translations, and a single probability
$\nu_{\Est}((1-\varepsilon)\lambda,Q_{(2\eta+1)\ell},Q_{w\ell},\eta\beta)$ is considered. Since
the conductances are fixed here, $\nu_{i,\tau}$ may depend on the cell, and we state the
assumptions and the results uniformly in the cell.

\begin{figure}[t]
\centering
\begin{tikzpicture}[x=0.01405\linewidth,y=0.01405\linewidth,font=\footnotesize]
% panel (a): closed cells, the hill of u and a d-path from u
\hillsPanelA
\node[anchor=south west,inner sep=0pt] at (0,10.1) {(a)};
\foreach \h in {-5,0,5} {\draw[panelframe] (-0.6,\h) -- (0,\h);
  \node[left,font=\scriptsize,inner sep=1.5pt] at (-0.6,\h) {$\h$};}
\node[rotate=90] at (-3.9,1) {height $h$};
\node[right,inner sep=2pt] at (64,0) {$\LL$};
\node[inner sep=1pt] (u) at (20.2,-8.7) {$u$};
\figleader{(u.north)}{(23.25,-0.3)}
\node[inner sep=1.2pt,fill=black!18] at (29.5,1.5) {$H_u$};
% panel (b): the union of the hills and the surface
\begin{scope}[yshift=-21*0.01405\linewidth]
\hillsPanelB
\node[anchor=south west,inner sep=0pt] at (0,10.1) {(b)};
\foreach \h in {-5,0,5} {\draw[panelframe] (-0.6,\h) -- (0,\h);
  \node[left,font=\scriptsize,inner sep=1.5pt] at (-0.6,\h) {$\h$};}
\node[rotate=90] at (-3.9,1) {height $h$};
\node[right,inner sep=2pt] at (64,0) {$\LL$};
\node[inner sep=1pt] (fp) at (33.5,10.9) {$F_+$};
\figleader{(fp.south)}{(30.5,8.55)}
\node[inner sep=1pt] (fm) at (49.5,-8.7) {$F_-$};
\figleader{(fm.north)}{(52.4,-5.55)}
\draw[black,line width=0.4pt,-{Stealth[length=4pt,width=3.5pt]}] (24,-9.6) -- (40,-9.6);
\node[below] at (32,-9.7) {base $b$ (time)};
% key
\begin{scope}[yshift=-13.6*0.01405\linewidth]
\fill[closedcell] (0,-0.5) rectangle (1,0.5); \draw[panelframe] (0,-0.5) rectangle (1,0.5);
\node[right,inner sep=2pt] at (1.2,0) {closed cell};
\fill[hillcell] (13,-0.5) rectangle (14,0.5); \draw[panelframe] (13,-0.5) rectangle (14,0.5);
\node[right,inner sep=2pt] at (14.2,0) {open cell of a hill};
\fill[surfacecell] (30,-0.5) rectangle (31,0.5); \draw[panelframe] (30,-0.5) rectangle (31,0.5);
\node[right,inner sep=2pt] at (31.2,0) {cell of the surface $F$};
\draw[dpath] (49.5,0) -- (52.5,0);
\node[right,inner sep=2pt] at (52.7,0) {d-path from $u$};
\end{scope}
\end{scope}
\end{tikzpicture}
\caption{The construction of the surface for $d=1$ and a given realisation of the closed
cells, where the base $b$ of a cell is its time coordinate and the height $h$ is its spatial
coordinate. (a) A d-path from a closed cell
$u\in\LL$, and the hill $H_u$. Every vertical move of the path enters a closed cell, and its
other moves are diagonal moves towards height $0$. The hill consists of the cells between height
$0$ and a cell that is reached by a d-path from $u$. (b) The union of all hills and the surface
$F$, which contains over every base the first cell above and the first cell below this union.
Where no hill is present, the two sheets $F_+$ and $F_-$ meet at height $0$.}
\label{fig:hills}
\end{figure}
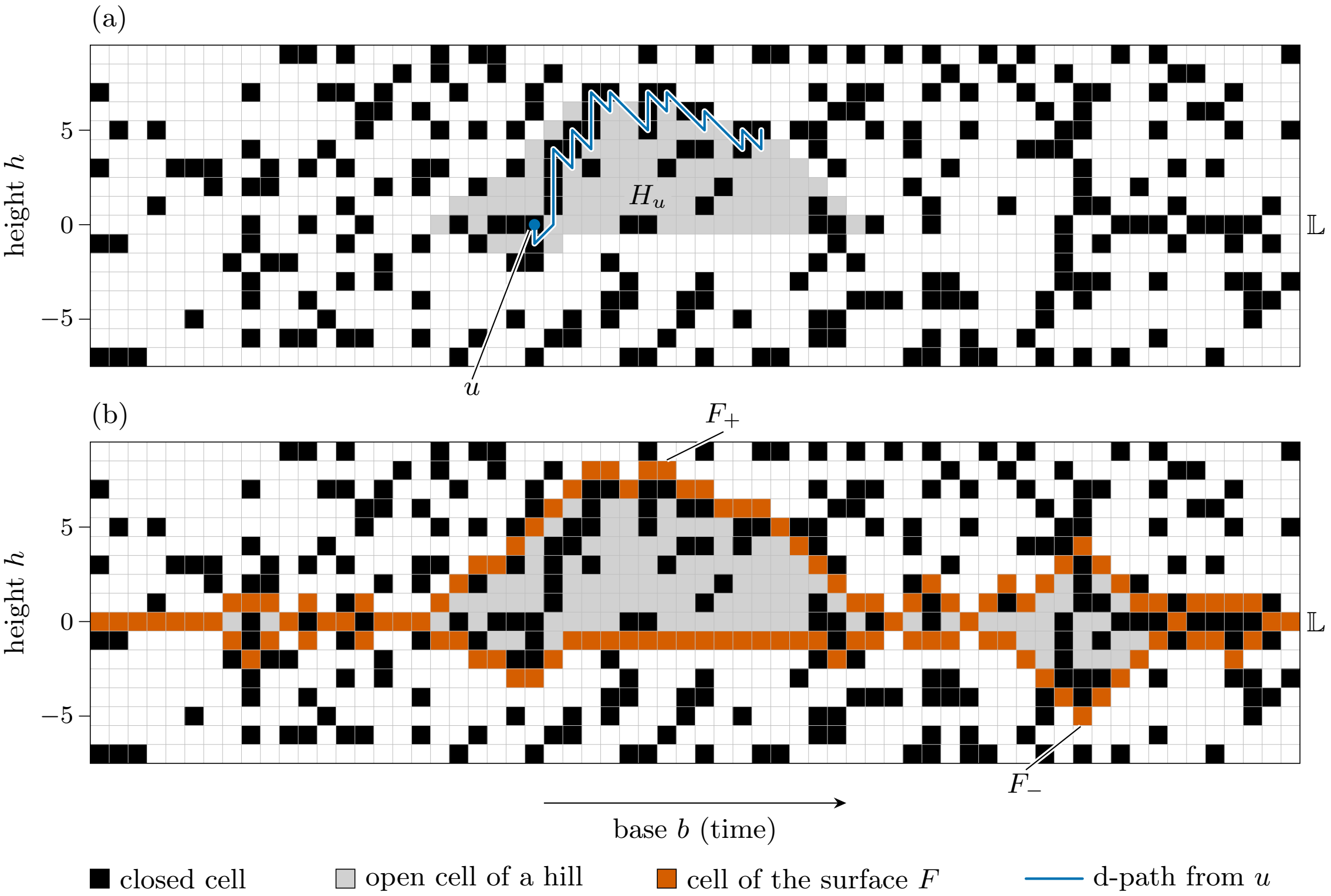

We also use the base-height index of \cite{GS19b}. One of the $d$ spatial coordinates of a cell
is called its \emph{height} $h\in\Z$, and the remaining $d-1$ spatial coordinates together with
the time coordinate form its \emph{base} $b\in\Z^d$. For $d=1$ the height of the cell $(i,\tau)$
is $i$ and its base is $\tau$. We write $\LL=\Z^d\times\{0\}$ for the set of cells of height
$0$, and we call a cell \emph{closed} if it is bad and \emph{open} if it is good. For independent site percolation, Lipschitz surfaces were introduced and
studied in \cite{DDGHS10,GH12}, and the construction of \cite[Section 3]{GS19b}, which we now
recall, is a modification of theirs. A \emph{d-path} is a finite sequence of distinct cells
$(b_0,h_0),(b_1,h_1),\dots$ which starts at a closed cell of $\LL$ and in which every move is
of one of the two kinds given in \cite[(3) and (4)]{GS19b}. A \emph{vertical} move keeps the
base, changes the height by one unit away from $0$ (from height $0$ in either direction), and
enters a closed cell. A \emph{diagonal} move changes the base by a unit vector, changes the
height by one unit towards $0$, and is allowed only from a cell of height different from $0$. No
condition is imposed on the cell which a diagonal move enters. A closed cell of $\LL$ alone is
also a d-path. A cell $(b,h)$ is \emph{reachable} from a closed $u\in\LL$ if there is a d-path
from $u$ to a cell $(b,h')$ with $hh'\ge0$ and $|h'|\ge|h|$. For $h\ne0$ this is the condition
$h'/h\ge1$ of \cite[Section 3]{GS19b}, and for $h=0$ it means that some d-path from $u$ visits a
cell with base $b$. For a closed $u\in\LL$ the
\emph{hill} $H_u$ is the set of the cells that are reachable from $u$, as in
\cite[Definition 3.1]{GS19b}, and $\rad_u(H_u)=\sup\{\|v-u\|_1:v\in H_u\}$; if $u$ is open then
$H_u$ is empty. For a cell $v\in\LL$ the \emph{mountain} $M_v$ is the union of all hills that
contain $v$. The functions $F_+\ge0\ge F_-$ on $\Z^d$ are defined from the mountains as in
\cite[Definition 3.2]{GS19b}. For a base $b$ we let $F_+(b)=F_-(b)=0$ if the mountain of the
cell $(b,0)$ is empty. Otherwise we let $F_+(b)=1+h_+$ and $F_-(b)=-1-h_-$, where $h_+$ is the
supremum of the $h\ge0$ such that the cell $(b,h)$ belongs to this mountain, and $h_-$ is the
supremum of the $h\ge0$ such that the cell $(b,-h)$ belongs to it. So, if $h_+$ and $h_-$ are
finite, the cells $(b,F_+(b))$ and $(b,F_-(b))$ lie just outside the mountain on its two sides.
Note that $F_+(b)=0$ if and only if $F_-(b)=0$. Let
$F=\bigcup_{b}\{(b,F_-(b)),(b,F_+(b))\}$, as in \cite[Definition 3.3]{GS19b}. We say that
$F_+$ and $F_-$ are \emph{Lipschitz} if their values at any two bases at $\ell^1$-distance $1$
differ by at most $1$. If $F_+$ and $F_-$ are finite and Lipschitz, then $F$ is a
\emph{two-sided Lipschitz surface} in the sense of \cite[Definition 2.4]{GS19b}, and we say
that the surface exists. We call the cell with base $0$ and height $0$ the origin.
\Cref{fig:hills} shows a d-path, a hill and the surface in the case $d=1$, and
\cref{fig:surface} shows the surface over a two-dimensional base.

By \cite[Theorem 3.1]{GS19b}, which is stated for every $d\ge1$ and for events whose law is
invariant under translations, if $\sum_{r\ge1}r^d\,\Prob[\rad_0(H_0)>r]<\infty$ then almost
surely $F_+$ and $F_-$ are finite and Lipschitz, and all cells of $F$ are good. The proof uses
the invariance only to compare the hills of different cells of $\LL$. It gives the same
conclusion without the invariance if
\begin{equation}
\label{eq:summable}
  \sum_{r\ge1}r^d\,\sup_{u\in\LL}\Prob\big[\rad_u(H_u)>r\big]\ <\ \infty ;
\end{equation}
see \cref{sec:proofmain}.

\subsection{Results}
\label{sec:results}

Our results are stated in terms of the following functions. For a number $C\ge1$ and $r>1$ let
\[
  \Phi_1(r)=\frac{\sqrt r}{(\log r)^{C}},\qquad \Phi_2(r)=\frac{r}{(\log r)^{C}},\qquad
  \Phi_d(r)=\frac rC\quad\text{for }d\ge3 .
\]
Our first result is the bound on the hills. It contains the analogue of
\cite[Theorem 2.1]{GS19b} for $d=1$, with the assumption \eqref{eq:conf} on the displacement.

\begin{theorem}
\label{thm:main}
Let $d\ge1$, and let the conductances, the tessellation and the events $\Est(i,\tau)$ be as
described above. Fix $\varepsilon\in(0,1)$ and $w>0$ such that
\begin{equation}
\label{eq:conf}
  \Prob_x\big[X_s-x\in Q_{w\ell}\text{ for all }s\in[0,\eta\beta]\big]\ \ge\ 1-\frac\varepsilon8
  \qquad\text{for every }x\in\Z^d .
\end{equation}
There are positive numbers $\alpha_0$, $C$ and $r_0$, which depend only on $d$, $C_M$,
$\varepsilon$, $\eta$ and the ratio $\beta/\ell^2$, such that the following holds, with $\Phi_d$
as defined above for this $C$. If
\begin{equation}
\label{eq:alpha}
  \alpha\ :=\ \min\Big\{C_M^{-1}\varepsilon^2\lambda_0\ell^d,\
  \inf_{(i,\tau)\in\Z^{d+1}}\log\Big(\frac1{1-\nu_{i,\tau}}\Big)\Big\}\ \ge\ \alpha_0 ,
\end{equation}
then for every $u\in\LL$ and every integer $r\ge r_0$ the probability that there is a d-path
from $u$ to a cell $v$ with $\|v-u\|_1\ge r$ is at most $\exp\{-\alpha\,\Phi_d(r)\}$. In
particular,
\begin{equation}
\label{eq:hillbound}
  \Prob\big[\rad_u(H_u)\ge r\big]\ \le\ \exp\{-\alpha\,\Phi_d(r)\}
  \qquad\text{for every $u\in\LL$ and every integer }r\ge r_0 .
\end{equation}
Consequently, a two-sided Lipschitz surface $F$ on which $\Est(i,\tau)$ holds for all
$(i,\tau)\in F$ almost surely exists.
\end{theorem}

\begin{remark}
\label{rem:conf}
We briefly explain the assumption \eqref{eq:conf}. In the definition of $\nu_{i,\tau}$ the
particles are conditioned to have displacement inside $Q_{w\ell}$ during the super-interval.
Then the particles that are relevant for the event remain close to the super-cube, which is
convenient when $\nu_{i,\tau}$ is estimated. The particles of the system are not conditioned, and \eqref{eq:conf}
states that a particle has displacement inside $Q_{w\ell}$ with probability at least
$1-\varepsilon/8$. Since the intensity in the definition of $\nu_{i,\tau}$ is smaller than the
intensity of the system by the factor $1-\varepsilon$, this allows us to find particles with the
conditioned law among the particles of the system; see the end of the proof of
\cref{lem:onecell}.

In \cite[Theorem 2.1]{GS19b} the assumption \eqref{eq:conf} does not appear. Instead it is
assumed that $\beta/\ell^2<c_0$ for a constant $c_0$ and that
\begin{equation}
\label{eq:wbound}
  w\ \ge\ \sqrt{\frac{\eta\beta}{c_2\ell^2}\log\Big(\frac{8c_1}{\varepsilon}\Big)} ,
\end{equation}
where $c_1$ and $c_2$ are the constants of the exit estimate \cite[Lemma 5.2]{GS19b}, which is
\cref{lem:rw}(i) below. This estimate bounds the probability that a random walk moves further
than $r$ within time $t$ by $c_1\exp\{-c_2r^2/t\}$, as for Brownian motion. It holds only if $t$
is at least a constant multiple of $r$. For shorter times the walk has to make at least $r$
jumps in a time much shorter than $r$, and the probability of this can be larger than the bound.
The proof of \cite[Lemma 5.3]{GS19b} uses \eqref{eq:conf}, which it obtains from
\eqref{eq:wbound} and the exit estimate. So it requires in addition that $\eta\beta>cw\ell$,
where $c$ is the third constant of the lemma. That is, \eqref{eq:wbound} and $\eta\beta>cw\ell$
together imply \eqref{eq:conf}, and for fixed $\eta$, $w$ and $\beta/\ell^2$ the second condition
holds if $\ell$ is large enough. The example in \cref{sec:example} shows that \eqref{eq:wbound}
alone is not sufficient for the conclusion of the theorem. It does not show that the condition
$\eta\beta>cw\ell$ is necessary, and we therefore assume \eqref{eq:conf} itself. Apart from this,
the assumptions of \cref{thm:main} are those of \cite[Theorem 2.1]{GS19b}, with $\ell\ge1$ and
with the changes explained in \cref{rem:etabeta} and in the setting above. The ratio
$\beta/\ell^2$ may be any positive number here.
\end{remark}

\begin{remark}
\label{rem:unconditioned}
The assumption \eqref{eq:conf} is needed only because the particles in the definition of
$\nu_{i,\tau}$ are conditioned. It is used in one step, at the end of the proof of
\cref{lem:onecell}. That step also shows that \cref{thm:main} holds without \eqref{eq:conf}, and
with the same $\alpha_0$, if $\nu_{i,\tau}$ is replaced by the probability that $\Est(i,\tau)$
holds if at time $\tau\beta$ the particles in the super-cube form a Poisson point process of
intensity $(1-\varepsilon)\lambda$ and they move during the super-interval as independent random
walks, without any conditioning.
\end{remark}

\begin{remark}
\label{rem:rate}
The number $\alpha_0$ does not depend on $\ell$, on $\lambda_0$, on $w$ or on the events. So,
once $\varepsilon$, $\eta$ and $\beta/\ell^2$ are fixed, the assumption \eqref{eq:alpha} holds
if the expected number of particles in a cube of the tessellation is large enough and the
probabilities $\nu_{i,\tau}$ are close enough to $1$, whatever the values of $\ell$ and
$\lambda_0$ are. In the proof of \cite{GS19b} this is not so. The multi-scale construction has an integer
parameter $m$, which determines the ratios of the side lengths of the cells of consecutive
scales, and $\alpha_0$ depends on $m$. In the proof of \cite[Lemma 5.3]{GS19b} the parameter
$m$, and with it $\alpha_0$, is chosen depending also on $\ell$, through the condition on $K-K'$
in the mixing result \cite[Theorem 4.1]{GS19b} and through the sum over the sites in
\cite[(23)]{GS19b}. The proof in \cref{sec:prelim} avoids this.

We now compare the bound \eqref{eq:hillbound} with the bounds of \cite{GS19b}. For
$d\ge2$, \cref{thm:main} gives the statement of \cite[Theorem 2.1]{GS19b} under the assumption
\eqref{eq:conf}, and the exponent in \eqref{eq:hillbound} is of the same order in $r$ as the one
in \cite[Proposition 6.1]{GS19b}, that is, of order $r$ for $d\ge3$ and of order $r$ up to a
power of $\log r$ for $d=2$. For $d=1$ the exponent is of order $\sqrt r$ up to a power of
$\log r$, which is the order that \cite[Lemma 5.6]{GS19b} suggests. The powers of $r$ are
optimal, up to the logarithmic factors for $d\le2$. Intuitively, a hill of radius $r$ arises if
the cells at two neighbouring cubes are bad during $r$ consecutive time intervals, and for
suitable events it suffices for this that no particle is at two given sites at $r$ given times.
The probability of the latter is at least exponentially small in the expected number of sites
that a random walk visits in $r$ steps, which is of order $\sqrt r$ for $d=1$, of order $r/\log r$ for
$d=2$ and of order $r$ for $d\ge3$. In \cref{sec:lower} we make this precise in an example in
which, for every $r\ge1$, the
probability in \eqref{eq:hillbound} is at least $\exp\{-C'\alpha\sqrt r\}$ for $d=1$, at least
$\exp\{-C'\alpha\,r/\log(r+1)\}$ for $d=2$ and at least $\exp\{-C'\alpha\,r\}$ for $d\ge3$,
where $C'$ does not depend on $r$ and $\alpha$. In particular, for $d=2$ the bound
\eqref{eq:hillbound} does not hold with $\Phi_2(r)$ replaced by $r/(\log r)^q$ for any $q<1$.
We do not know whether a power of $\log r$ is needed for $d=1$, and we do not know the smallest
power for $d=2$. For the existence of the surface only \eqref{eq:summable} is needed.
\end{remark}

\begin{remark}
\label{rem:etabeta}
The event of a cell depends on the particles during the super-interval, which has length
$\eta\beta$. In the statement of \cite[Theorem 2.1]{GS19b} the displacement of the conditioned
particles is controlled only during a time $\beta$, that is, the last argument of $\nu_{\Est}$ is
written as $\beta$. The quantity that the proof uses is the one in \cite[(22)]{GS19b} and in
\cite[Proposition 6.1]{GS19b}, in which the displacement is controlled during the whole
super-interval. We define $\nu_{i,\tau}$ in this form.
\end{remark}

As in \cite{GS19b}, we say that $F$ \emph{surrounds} the origin at distance $D$ if every
nearest-neighbour path of cells that starts at the origin and reaches $\ell^1$-distance larger
than $D$ from it intersects $F$. Our second result is the analogue of
\cite[Theorem 2.2]{GS19b}, for every $d\ge1$ and with the assumption \eqref{eq:conf}. It is
stated in terms of the set of the bases $b$ with $F_+(b)\ne0$, that is, of the bases at which
the two sheets of the surface do not meet. Recall that a base is a point $b\in\Z^d$, which
consists of the $d-1$ spatial coordinates other than the height and of the time coordinate, and
that $F_+$ and $F_-$ are functions of the base. A base has no height. One can also identify
the base $b$ with the cell $(b,0)$ of height $0$, so that the set of the bases is identified
with $\LL$.
We say that a sequence of bases is a
\emph{$*$-path} if any two consecutive bases are at $\ell^\infty$-distance $1$, and that a set
of bases is \emph{$*$-connected} if any two of its elements are joined by a $*$-path in the set.
Every nearest-neighbour path of bases is a $*$-path, and for $d=1$ the two notions agree. In
words, a $*$-path is a path in the hyperplane $\LL$ which may also make diagonal steps.

\begin{theorem}
\label{thm:surround}
Let $d\ge1$ and assume the conditions of \cref{thm:main}, with \eqref{eq:alpha}. There are $C$
and $r_0$, which depend only on $d$, $C_M$, $\varepsilon$, $\eta$ and $\beta/\ell^2$, such that
the following holds, with $\Phi_d$ as defined in \cref{sec:results} for this $C$. For
a base $b\in\Z^d$ and an integer $r\ge1$ let $\mathcal C_r(b)$ be the event that there is a
$*$-path of bases $b=b_0,b_1,\dots,b_n$ such that $\|b_n-b\|_1\ge r$ and $F_+(b_i)\ne0$ for
every $i$. Then
\begin{equation}
\label{eq:nozero}
  \Prob\big[\mathcal C_r(b)\big]\ \le\ \exp\{-\alpha\,\Phi_d(r)\}
  \qquad\text{for every base $b$ and every integer }r\ge r_0 .
\end{equation}
Consequently, for every integer $r\ge r_0$,
\[
  \Prob\big[F\text{ does not surround the origin at distance }r\big]\ \le\
  \exp\{-\alpha\,\Phi_d(r)\} ,
\]
and almost surely all $*$-connected components of the set of the bases $b$ with $F_+(b)\ne0$
are finite. In particular, for $d=1$ almost surely $F_+(b)=F_-(b)=0$ for infinitely many $b>0$ and for
infinitely many $b<0$.
\end{theorem}

For $d=1$ the base of a cell is its time coordinate, so $F_+$ and $F_-$ are functions on $\Z$,
and $\mathcal C_r(b)$ is the event that $F_+$ has no zero in $\{b,\dots,b+r\}$ or no zero in
$\{b-r,\dots,b\}$. The bound on the probability that $F$ does not surround the origin follows
from \eqref{eq:nozero} and the following fact, which is \cref{lem:surround} below. Almost
surely, $F$ does not surround the origin at distance $r$ if and only if there is a
nearest-neighbour path in the set $\{b\in\Z^d:F_+(b)\ne0\}$ from the base $0$ to a base $b$
with $\|b\|_1\ge r+1$. Since the $*$-connected components of this set are finite, so are its
connected components with respect to nearest neighbours. That is, the set $\LL\setminus F$
contains only finite connected components, both for nearest neighbours and for the adjacency of
\cite[Section 8]{GS19b}, in which two distinct cells are adjacent if their indices differ by at
most one in every coordinate. In \cite{GS19b} this property is the definition of percolation of
$F$ within $\LL$; see the text before \cite[Theorem 2.3]{GS19b}. We do not use this term, since
the property does not state that the cells of $F$ in $\LL$ form an infinite connected set. For
$d=1$ the set $\LL$ is a line. Then the property only states that $F_+$ and $F_-$ vanish at
infinitely many bases on both sides of the origin, whereas the cells of $F$ in $\LL$ form an
infinite connected set only if $F_+$ vanishes at all bases of a half-line. We do not consider
\cite[Theorem 2.3]{GS19b} here, which concerns the cells of $F$ in $\LL$ for $d\ge2$ under
additional assumptions. Its proof, like the proof of \cite[Theorem 2.2]{GS19b}, uses
\cite[Lemmas 5.2 to 5.4]{GS19b}, so \cref{rem:conf} applies to it as well.

We now return to the applications of \cite[Theorem 2.1]{GS19b} and to the two points of
\cref{sec:background}. We first consider the assumption \eqref{eq:conf} on the displacement. In
\cite{GS19a} and in the proof of \cite[Theorem 1.2]{BS23} the numbers $\eta$, $\varepsilon$ and
$w$ and the ratio $\beta/\ell^2$ are fixed such that \eqref{eq:wbound} holds, and $\ell$ is then
taken large. In \cite{GS18} the ratio $\beta/\ell^2$ is also fixed first and $\ell$ is made
large later. Then $\eta\beta>cw\ell$, so that \eqref{eq:conf} holds by \cref{rem:conf}. In the
proof of \cite[Theorem 1.4]{BS23} the side length $\ell$ is not required to be large. It can be
taken large, however, since the estimate \cite[Lemma 4.1]{BS23} holds for every $\ell$ and the
density of the particles is chosen last. Moreover, in both proofs of \cite{BS23} the probability
of the event is estimated for particles which are not conditioned, see
\cite[(3.8) and (4.8)]{BS23}, which is the situation of \cref{rem:unconditioned}. Hence the
assumption on the displacement, which is missing in \cite[Theorem 2.1]{GS19b}, holds in these
applications, and they are not affected by it.

We now turn to $d=1$. In \cite{BS23} the theorem is stated without a restriction on the
dimension, as \cite[Theorem 2.3]{BS23}, and it is used for $d=1$. According to
\cite[Remark 2.4]{BS23} the proof of \cite{GS19b} also applies in this case. As explained in
\cref{sec:background}, this is not so, since the count of paths in that proof fails for $d=1$.
\Cref{thm:main,thm:surround} show that the statement itself is correct. For $d=1$ they give the
existence of the surface and the fact that it surrounds the origin at a finite distance, which
is the conclusion of \cite[Theorem 2.3]{BS23}. They also give that the surface contains cells of
height $0$ at infinitely many times, which is the property of the surface that is used for
$d=1$ in \cite[Section 3]{BS23}. So the theorem can be applied for $d=1$ in the way in which it
is applied in \cite{BS23}, and together with the previous paragraph this closes the gap in
\cite{BS23} for $d=1$. The choice of the events in \cite{BS23} and the estimates of their
probabilities are not affected by this, and we do not discuss them here.

\subsection{Idea of the count}
\label{sec:idea}

We now explain how the bound of \cref{thm:main} is obtained. Let $u\in\LL$, and consider a
d-path from $u$ to a cell at distance at least $r$ from $u$. We have to show that such a path
exists only with small probability. Recall that every vertical move of the path enters a bad
cell and increases the distance from height $0$ by one, and that every diagonal move decreases
this distance by one; see \cref{fig:hills}. So at least half of the moves of the path are
vertical, and the path enters at least of order $r$ bad cells. If the cells were bad
independently of one another, each with probability at most $e^{-\alpha}$ for a large $\alpha$,
then a union bound over all paths would give a bound of the form $\exp\{-c\alpha r\}$ in every
dimension. However, the cells are far from independent. A region that contains few particles
tends to make many cells bad at the same time, and it is likely to contain few particles for a
long time.

To deal with this, we use cells of all scales, as in \cite{GS19b}. Every cell of scale $k$ has
a \emph{parent}, which is a cell of scale $k+1$ that contains it in space and begins before it
in time. The \emph{ancestor} of scale $k$ of a cell of the tessellation is obtained by taking
the parent $k-1$ times, so the ancestor of scale $1$ is the cell itself. Roughly, a cell of
scale $k\ge2$ is \emph{multi-scale bad} if some part of it contains too few particles, although
this is not the case for its parent, and a cell of scale $1$ is multi-scale bad if it is bad
although there are enough particles around it. We will use two properties of these events.
First, almost surely every bad cell has an ancestor that is multi-scale bad; see
\cref{lem:assigned}. We assign to each bad cell the first such ancestor, that is, the one of
the smallest scale. Second, if $z$ cells of the same scale $k$ are far enough from one another,
in which case we call them well separated, then the probability that all of them are multi-scale
bad is at most $\exp\{-cz\psi_k\}$ for a constant $c$; see \cref{lem:prob}. Here $\psi_1=\alpha$,
and for $k\ge2$ the weight $\psi_k$ is at least of order $\alpha(\ell_{k-1}/\ell)^d$, up to a
power of $k$. So a multi-scale bad cell of a large scale is very unlikely.

\begin{figure}[t]
\centering
\begin{tikzpicture}[x=0.0236\linewidth,y=0.0236\linewidth,font=\footnotesize]
\jumpsPicture
\node[right,inner sep=2pt] at (36,0) {$\LL$};
\node[inner sep=1pt] at (4.5,-1.15) {$u$};
\node[rotate=90] at (-3.4,4) {height $h$};
\draw[black,line width=0.4pt,-{Stealth[length=4pt,width=3.5pt]}] (22.5,-1.3) -- (31.5,-1.3);
\node[below] at (27,-1.4) {base $b$ (time)};
% side lengths of the set of descendants of the cell of scale k
\draw[extline] (2,6.5) -- (2,9.9); \draw[extline] (22,6.5) -- (22,9.9);
\draw[dimline] (2,9.5) -- (22,9.5);
\node[above,inner sep=2pt] at (12,9.5) {$\beta_k/\beta$ cells};
\draw[extline] (2,0.5) -- (-1.3,0.5); \draw[extline] (2,6.5) -- (-1.3,6.5);
\draw[dimline] (-0.9,0.5) -- (-0.9,6.5);
\node[rotate=90,above,inner sep=2pt] at (-0.9,3.5) {$\ell_k/\ell$ cells};
% and of the cell of scale k'
\draw[extline] (26,3.5) -- (26,9.9); \draw[extline] (34,3.5) -- (34,9.9);
\draw[dimline] (26,9.5) -- (34,9.5);
\node[above,inner sep=2pt] at (30,9.5) {$\beta_{k'}/\beta$ cells};
% key
\begin{scope}[yshift=-4.3*0.0236\linewidth]
\draw[dpath] (0,0) -- (2,0); \node[right,inner sep=2pt] at (2.1,0) {d-path};
\fill[closedcell] (7.6,-0.4) rectangle (8.4,0.4);
\node[right,inner sep=2pt] at (8.5,0) {bad cell entered by the path};
\fill[ancestorbox] (21.6,-0.4) rectangle (23.4,0.4);
\draw[ancestorboxframe] (21.6,-0.4) rectangle (23.4,0.4);
\node[right,inner sep=2pt] at (23.5,0) {descendants of one cell};
\end{scope}
\begin{scope}[yshift=-5.8*0.0236\linewidth]
\draw[jump] (0,0) -- (2.4,0); \node[right,inner sep=2pt] at (2.5,0) {jump};
\draw[keptmoves] (7.6,0) -- (9.6,0);
\node[right,inner sep=2pt] at (9.8,0) {moves between the jumps};
\end{scope}
\end{tikzpicture}
\caption{The jumps in the count, for $d=1$ and drawn as in \cref{fig:hills}(a). The two grey
rectangles are the sets of the descendants of two cells, of a scale $k$ and of a smaller scale
$k'$. Such a set has $\beta_k/\beta$ cells in the time direction and $\ell_k/\ell$ cells in every
spatial direction, and $\Delta_k$ is the larger of these two numbers, which in the picture is
$\beta_k/\beta$. The bad cells that the path enters inside a rectangle have the corresponding
cell of scale $k$ or $k'$ as their assigned ancestor, and the bad cells outside the rectangles
are their own assigned ancestors. The part of the path from the move into the first bad cell with a given
assigned ancestor up to the last such cell is replaced by a jump. This part may leave the
rectangle. A jump changes every coordinate by at most $\Delta_k$, and the moves between the
jumps are diagonal moves towards height $0$.}
\label{fig:jumps}
\end{figure}
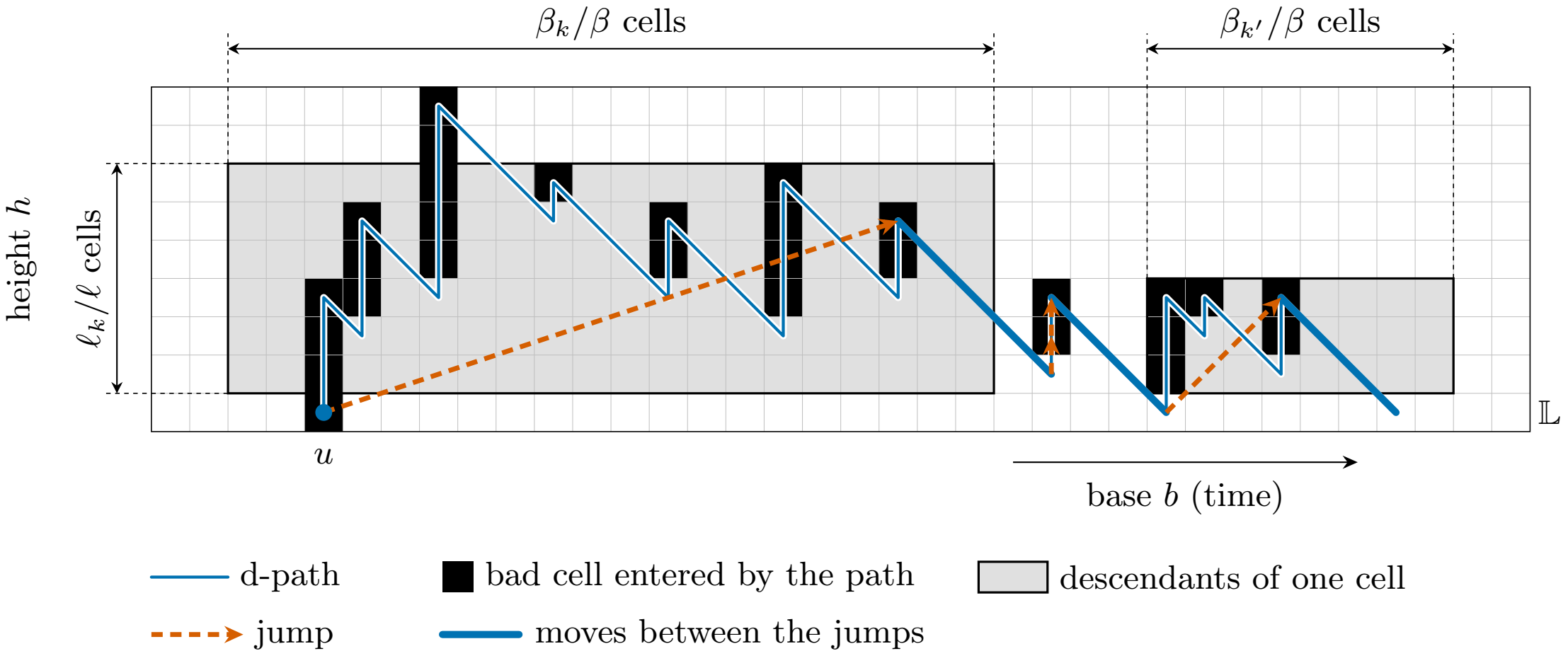

On the other hand, a single cell of scale $k$ can be the assigned ancestor of many bad cells.
We call the cells of the tessellation that have a given cell of scale $k$ as their ancestor the
\emph{descendants} of this cell. They form a product of intervals, which consists of
$\ell_k/\ell$ consecutive cells in every spatial direction and of $\beta_k/\beta$ consecutive
cells in the time direction, where $\beta_k$ is the length of the time interval of a cell of
scale $k$. Let $\Delta_k$ be the larger of these two numbers, so that two descendants of the
same cell of scale $k$ differ by less than $\Delta_k$ in every coordinate; see
\cref{fig:jumps}. The time intervals are chosen such that $\beta_k$ is of the order of
$\ell_{k-1}^2$ up to a power of $k$, which is the time that a random walk needs to travel a
distance of order $\ell_{k-1}$. Therefore $\Delta_k$ is of order $(\ell_{k-1}/\ell)^2$ up to a
power of $k$, whereas $\Delta_1=1$.

We now read the d-path from its start, as in \cref{fig:jumps}. Its first move is vertical and
enters a bad cell. Consider the assigned ancestor of this cell, and let $k$ be its scale. Later
the path may enter further bad cells with the same assigned ancestor. We replace the part of the
path which begins with the first move and ends at the last of these cells by a single
\emph{jump}. All these cells are descendants of the same cell of scale $k$, so the jump changes
every coordinate by at most $\Delta_k$, and in particular it increases the distance from height
$0$ by at most $\Delta_k$. It does not matter what the path does between the first and the last
of these cells, and it may also visit cells that are not descendants of the assigned ancestor.
After the jump we continue in the same way. The path makes diagonal moves until its next
vertical move, which enters a bad cell. The assigned ancestor of this cell differs from that of
the first jump, since the first jump ends at the last bad cell with its assigned ancestor. We
replace the part of the path from this move up to the last bad cell with the new assigned
ancestor by a second jump. In this way the path is replaced by a sequence of jumps, which
belong to distinct assigned ancestors, and all moves between the jumps are diagonal.

Let $S$ be the sum of the numbers $\Delta_k$ over all jumps, where $k$ is the scale of the
assigned ancestor of the jump. A jump increases the distance from height $0$ by at most
$\Delta_k$, and every move between the jumps decreases it by one. Since this distance is $0$
at the start of the path and is never negative, there are at most $S$ moves between the jumps. Moreover, a jump changes every
coordinate by at most $\Delta_k$, and a diagonal move changes every coordinate by at most one.
So the last cell of the path differs from $u$ by at most $2S$ in every coordinate, and since
it is at distance at least $r$ from $u$, we obtain that $S$ is at least of order $r$. In words,
a path that reaches distance $r$ needs assigned ancestors whose sets of descendants have total
side length at least of order $r$. Note that $S$ may be much larger than $r$, since the path may
reach this distance only after long detours.

The jumps may have different scales, and we now pass to a single scale. Let $S_k$ be the part
of the sum $S$ which comes from the jumps of scale $k$, so that $\sum_{k\ge1}S_k=S$, and let
$w_k=6/(\pi^2k^2)$, so that $\sum_{k\ge1}w_k=1$. Then there is a scale $k$ with $S_k\ge w_kS$,
since otherwise the sum of the numbers $S_k$ would be smaller than $S$. We consider only this
scale. In this step we lose the factor $w_k$, which is only a power of $k$. There are
$S_k/\Delta_k$ jumps of scale $k$, and their assigned ancestors are distinct multi-scale bad
cells of scale $k$. A cell of scale $k$ fails to be well separated from only $M_k$ cells of
scale $k$, where $M_k$ is of the order of a power of $k$; see \cref{lem:sep}. Hence among the
assigned ancestors of scale $k$ we can select $z\ge1$ cells that are mutually well separated,
with $z$ at least of order $S_k/(\Delta_kM_k)$. To summarise, if the d-path exists, then there
are a scale $k$ and $z$ well separated multi-scale bad cells of scale $k$ such that $z\Delta_k$
is at least of order $S$, and therefore at least of order $r$, in both cases up to a power of
$k$.

It remains to bound the probability that such cells exist, for given $k$ and $z$, by a union
bound over the possible choices of the $z$ cells. For this we use that the selected cells occur
in a certain order along the sequence of jumps and diagonal moves, whose total length is at most
of order $S$. So one gets from $u$ to the first selected cell, from there to the second, and so
on, by steps whose lengths add up to at most of order $z\Delta_k$, up to a power of $k$. That
is, on average a step has length at most of order $\Delta_k$, and the number of ways to choose
the $z$ cells is at most $\exp\{Cz(1+\log\Delta_k)\}$ for a constant $C$. On the other hand,
$z$ given well separated cells of scale $k$ are all multi-scale bad with probability at most
$\exp\{-cz\psi_k\}$. If $\alpha$ is large enough, then $c\psi_k\ge2C(1+\log\Delta_k)$ for every
$k$, since $\psi_k$ is at least of order $\alpha(\ell_{k-1}/\ell)^d$ and $\Delta_k$ is of order
$(\ell_{k-1}/\ell)^2$, in both cases up to a power of $k$. This holds in every dimension, and it
is the point at which the count differs from the one in \cite{GS19b}. There the cells of a path
have different scales, and in \eqref{eq:est32} the size of a large cell has to be compared with
the weights of the small cells of the path. Here the size $\Delta_k$ is compared only with the
weight $\psi_k$ of a cell of the same scale.

The union bound therefore gives a probability of at most $\exp\{-\frac c2z\psi_k\}$ for given
$k$ and $z$, and it remains to see how small $z\psi_k$ can be. Let $k\ge2$, write
$x=\ell_{k-1}/\ell$, and ignore the powers of $k$ for the moment. Then $\Delta_k$ is of order
$x^2$, so $z$ is at least of order $\max\{1,r/x^2\}$, and $\psi_k$ is at least of order
$\alpha x^d$. Hence
\[
  z\,\psi_k\qquad\text{is at least of order}\qquad
  \alpha\max\Big\{1,\frac r{x^2}\Big\}\,x^d\ =\ \alpha\max\big\{x^d,\ r\,x^{d-2}\big\} .
\]
For $d=1$ the right-hand side is $\alpha\max\{x,r/x\}\ge\alpha\sqrt r$, and it is of this order
if $x$ is of order $\sqrt r$. That is, the bound for $d=1$ comes from a single multi-scale bad
cell whose descendants extend over of order $r$ cells in the time direction. For $d=2$ the
right-hand side is $\alpha\max\{x^2,r\}\ge\alpha r$, and for $d\ge3$ it is at least $\alpha r$
since $x\ge1$. For the scale $k=1$ we have that $\Delta_1=1$ and $\psi_1=\alpha$, which gives
$\alpha r$ in every dimension. A sum over $k$ and $z$ then gives the exponents of
\cref{thm:main}, up to the powers of $k$ that we have ignored. For $d\le2$ all scales $k$ up to
order $\log r$ have to be taken into account, and the powers of $k$ lead to the powers of
$\log r$ in $\Phi_1$ and $\Phi_2$. For $d\ge3$ the powers of $k$ are compensated by the factor
$x^{d-2}$, and no logarithm appears.

The count is carried out in \cref{sec:count} for a class of walks which we call marked walks,
and it is applied to d-paths in \cref{sec:proofmain}. For \cref{thm:surround} we apply the same
count to a walk that is composed of several d-paths; see \cref{sec:proofsurround}.

The structure of this paper is as follows. In \cref{sec:prelim} we define the multi-scale events
and prove the estimates on their probabilities. In \cref{sec:count} we carry out the count at a
single scale. In \cref{sec:proofmain,sec:proofsurround} we prove \cref{thm:main,thm:surround}.
\Cref{sec:example} contains the examples for the assumption on the displacement, and
\cref{sec:lower} contains the lower bounds.

\section{The multi-scale construction}
\label{sec:prelim}

Throughout \cref{sec:prelim,sec:count,sec:proofmain,sec:proofsurround} we assume the conditions
of \cref{thm:main}, and we write $v=\beta/\ell^2$. For $A\subseteq\Z^d$ we write
$\mu(A)=\sum_{x\in A}\mu_x$, and we note that $2dC_M^{-1}\le\mu_x\le2dC_M$ for every $x$.

\subsection{Random walk estimates}

Let $p_t(x,y)=\Prob_x[X_t=y]$. The random walk is reversible with respect to $\mu$, that is,
$\mu_xp_t(x,y)=\mu_yp_t(y,x)$. We will need the following two estimates.

\begin{lemma}
\label{lem:rw}
There are constants $c_1,c_3,C_4\ge1$, $c_2>0$ and $\theta\in(0,1]$, which depend only on $d$
and $C_M$, such that the following holds for all $x,x',y\in\Z^d$.
\begin{enumerate}[(i)]
\item If $r>0$ and $t\ge c_3r$, then
  $\Prob_x\big[\sup_{s\le t}\|X_s-x\|_\infty>r\big]\le c_1\exp\{-c_2r^2/t\}$.
\item If $t\ge4$ and $1\le\|x-x'\|_1\le\sqrt t/2$, then
  \[
    \big|p_t(x,y)-p_t(x',y)\big|\ \le\ C_4\,\mu_y\,t^{-d/2}\Big(\frac{\|x-x'\|_1}{\sqrt t}\Big)^{\theta} .
  \]
\end{enumerate}
\end{lemma}

Part (i) is the exit estimate \cite[Lemma 5.2]{GS19b}; see also \cite[Proposition 4]{GS19a}. For
part (ii), note that $p_s(z,y)/\mu_y=p_s(y,z)/\mu_z$ is, as a function of $(z,s)$, a solution of
the heat equation of the random walk. The oscillation argument in the proof of
\cite[Proposition 3]{GS19a}, applied with $x_0=x_1=x$, $x_2=x'$ and $r_0=\sqrt t$, bounds the
left-hand side of (ii) by $C\mu_y(\|x-x'\|_1/\sqrt t)^\theta$ times the supremum of
$p_s(y,z)/\mu_z$ over $z$ and $s\in[3t/4,t]$, and this supremum is at most $Ct^{-d/2}$ by
\cite[Proposition 1]{GS19a} and the Cauchy--Schwarz inequality. Here we use that for uniformly
elliptic conductances the estimates of \cite[Section 2]{GS19a} hold at all scales
\cite[Proposition 5]{GS19a}. The results of \cite{GS19a,GS19b} are stated for $d\ge2$ and for
random conductances. Their inputs are the parabolic Harnack inequality in continuous time and the
upper bounds on the kernel of the random walk. Delmotte proved these for every fixed weighted
graph that satisfies the volume doubling property, a Poincar\'e inequality and a local
ellipticity condition; see \cite[Theorem 2.1 and Propositions 3.1 and 3.4]{D99}, and the
discussion after \cite[Definition 1.3]{D99} for the form of the ellipticity condition that is
needed in continuous time. These conditions hold for $\Z^d$ with the conductances considered
here for every $d\ge1$, with constants that depend only on $d$ and $C_M$.

\subsection{Cells, ancestors and boxes}

We use the multi-scale tessellation of \cite[Section 4.1]{GS19b}, with half-open cubes. Let
$\theta$ be as in \cref{lem:rw}. We fix $\Theta\in(0,1]$ such that $1/\Theta$ is an integer and
$4\theta/\Theta\ge d+2$, and an integer $a\ge4/\Theta+1$. Both depend only on $d$ and $C_M$, and
$a\ge5$. The tessellation also depends on two integers $L\ge\eta+1$ and $m\ge\max\{2L,\sqrt\eta\}$,
which are fixed in \cref{sec:mixing} and depend only on $d$, $C_M$, $\varepsilon$, $\eta$ and
$v$. For each scale $k\ge1$ let
\[
  \ell_1=\ell,\qquad \ell_k=mk^a\ell_{k-1},\qquad \beta_1=\beta,\qquad
  \frac{\beta_{k+1}}{\beta_k}=m^2k^{2a-8/\Theta}(k+1)^{8/\Theta} ,
\]
and put $\ell_0=\ell/m$, so that
\begin{equation}
\label{eq:betak}
  \beta_k\ =\ v\,m^2\,k^{8/\Theta}\,\ell_{k-1}^2\qquad\text{for every }k\ge1 .
\end{equation}
Space is tessellated into the cubes
$S_k(i)=\{x\in\Z^d:i_j\ell_k\le x_j<(i_j+1)\ell_k\text{ for all }j\}$, $i\in\Z^d$, and time into
the intervals $T_k(\tau)=[\tau\beta_k,(\tau+1)\beta_k)$, $\tau\in\Z$. For each $k$ the cubes
$S_k(i)$ are disjoint, every cube of scale $k+1$ is the union of $(\ell_{k+1}/\ell_k)^d$ cubes of
scale $k$, and since $\ell_k\ge1$ we have that
\begin{equation}
\label{eq:cubesize}
  \mu(S_k(i))\ \ge\ 2d\,C_M^{-1}\,(\ell_k/2)^d .
\end{equation}
A \emph{cell of scale $k$} is a triple $(k,i,\tau)$, and its \emph{index} is
$(i,\tau)\in\Z^{d+1}$. We identify the cell $(1,i,\tau)$ with the cell $(i,\tau)$ of the
introduction and with the point $(i,\tau)\in\Z^{d+1}$. The scales are related by the maps
$\pi^{(1)}_k$ and $\gamma^{(1)}_k$ of \cite{GS19b}, which are given by
\[
  \pi^{(1)}_k(i)=i'\ \text{ if }\ S_k(i)\subseteq S_{k+1}(i'),\qquad
  \gamma^{(1)}_k(\tau)=\tau'\ \text{ if }\ \tau\beta_k\in T_{k+1}(\tau'+1) .
\]
We call $(k+1,\pi^{(1)}_k(i),\gamma^{(1)}_k(\tau))$ the \emph{parent} of the cell $(k,i,\tau)$.
Note that if $(k+1,i',\tau')$ is the parent of $(k,i,\tau)$ then
\begin{equation}
\label{eq:parenttime}
  \beta_{k+1}\ \le\ \tau\beta_k-\tau'\beta_{k+1}\ <\ 2\beta_{k+1} ,
\end{equation}
so the parent starts at least $\beta_{k+1}$ before the cell. For a cell $x=(i,\tau)$ of scale
$1$ and $k\ge1$ we call
\[
  a_k(x)\ =\ \big(k,\ \pi^{(1)}_{k-1}\circ\dots\circ\pi^{(1)}_1(i),\
  \gamma^{(1)}_{k-1}\circ\dots\circ\gamma^{(1)}_1(\tau)\big)
\]
the \emph{ancestor of scale $k$} of $x$, so that $a_1(x)=x$ and $a_{k+1}(x)$ is the parent of
$a_k(x)$.

\begin{lemma}
\label{lem:desc}
Let $k\ge1$. Every cell of scale $k$ is the ancestor of scale $k$ of exactly
\begin{equation}
\label{eq:Nk}
  N_k\ :=\ \Big(\frac{\ell_k}{\ell}\Big)^d\,\frac{\beta_k}{\beta}
\end{equation}
cells of scale $1$. Moreover, if $x,x'$ are cells of scale $1$ with $\|x-x'\|_\infty\le n$,
then the indices of $a_k(x)$ and $a_k(x')$ differ by at most $n+1$ in every coordinate.
\end{lemma}

\begin{proof}
For an integer $f\ge1$ we say that a map of $\Z$ onto $\Z$ is a \emph{step map of width $f$} if
it is non-decreasing and every integer is the image of exactly $f$ integers, which are then
consecutive. We have $\pi^{(1)}_k(i)=i'$ if and only if $i'_j=\lfloor i_j\ell_k/\ell_{k+1}\rfloor$
for every $j$, and $\ell_{k+1}/\ell_k$ is an integer. So each coordinate of $\pi^{(1)}_k$ is a
step map of width $\ell_{k+1}/\ell_k$. Similarly, $\gamma^{(1)}_k(\tau)=\tau'$ if and only if
$(\tau'+1)\beta_{k+1}/\beta_k\le\tau<(\tau'+2)\beta_{k+1}/\beta_k$, and $\beta_{k+1}/\beta_k$
is an integer. So $\gamma^{(1)}_k$ is a step map of width $\beta_{k+1}/\beta_k$. A composition of
two step maps is a step map, and its width is the product of their widths. Hence each spatial
coordinate of the index of $a_k(x)$ is the image of the corresponding coordinate of $x$ under a
step map of width $\ell_k/\ell$, and the time coordinate is the image of the time coordinate of
$x$ under a step map of width $\beta_k/\beta$. This gives \eqref{eq:Nk}. A step map of width $f$
maps two integers at distance at most $n$ to integers at distance at most $n/f+1\le n+1$, which
gives the second assertion.
\end{proof}

We also need larger cubes around the cubes of the tessellation. For $k\ge1$ and $i\in\Z^d$ we
call
\[
  U_k(i)\ =\ \bigcup_{i':\,\|i'-i\|_\infty\le L}S_k(i')
\]
the \emph{box} of $(k,i)$. It is a union of $(2L+1)^d$ cubes of scale $k$. Since $L\ge\eta+1$,
the box $U_1(i)$ contains all sites of the super-cube $i$.

Two cells $(k,i_1,\tau_1)$ and $(k,i_2,\tau_2)$ of the same scale are \emph{well separated} if
\[
  \big\|\pi^{(1)}_k(i_1)-\pi^{(1)}_k(i_2)\big\|_\infty>m\qquad\text{or}\qquad
  \big|\gamma^{(1)}_k(\tau_1)-\gamma^{(1)}_k(\tau_2)\big|>4 .
\]
For cells of the same scale this is the notion of \cite[Section 5]{GS19b}, which is defined
there in terms of the supports of the cells. We will need to know how many cells fail to be
well separated from a given one. Let
\begin{equation}
\label{eq:Mk}
  M_k\ :=\ 9\,(2m+1)^d\Big(\frac{\ell_{k+1}}{\ell_k}\Big)^d\frac{\beta_{k+1}}{\beta_k} .
\end{equation}

\begin{lemma}
\label{lem:sep}
Let $k\ge1$ and let $c$ be a cell of scale $k$. There are exactly $M_k$ cells $c'$ of scale $k$,
including $c$ itself, such that $c$ and $c'$ are not well separated. Consequently, every
sequence of $z$ distinct cells of scale $k$ has a subsequence of at least $z/M_k$ cells which
are mutually well separated.
\end{lemma}

\begin{proof}
Write $c=(k,i,\tau)$ and $c'=(k,i',\tau')$. The cells are not well separated if and only if
$\|\pi^{(1)}_k(i)-\pi^{(1)}_k(i')\|_\infty\le m$ and
$|\gamma^{(1)}_k(\tau)-\gamma^{(1)}_k(\tau')|\le4$. Recall from the proof of \cref{lem:desc}
that each coordinate of $\pi^{(1)}_k$ is a step map of width $\ell_{k+1}/\ell_k$ and that
$\gamma^{(1)}_k$ is a step map of width $\beta_{k+1}/\beta_k$. So the first condition holds for
exactly $(2m+1)^d(\ell_{k+1}/\ell_k)^d$ indices $i'$ and the second for exactly
$9\beta_{k+1}/\beta_k$ indices $\tau'$. This gives the first
assertion. For the second assertion we go through the sequence in order. We keep its first cell
and delete all later cells that are not well separated from it, then keep the first of the
remaining cells and proceed in the same way. Each cell that we keep causes the deletion of at
most $M_k-1$ others.
\end{proof}

\subsection{The multi-scale events}
\label{sec:events}

Let $\varepsilon_1=\varepsilon$ and $\varepsilon_k=\varepsilon_{k-1}-\varepsilon/k^2$ for
$k\ge2$, as in \cite{GS19b}, and put
\begin{equation}
\label{eq:deltak}
  \delta_k=\frac{\varepsilon}{32(k+1)^2},\qquad\text{so that}\qquad
  \varepsilon_k-\varepsilon_{k+1}=32\,\delta_k\quad\text{and}\quad
  \frac\varepsilon3\ <\ \varepsilon_k\ \le\ \varepsilon
\end{equation}
for every $k\ge1$; the lower bound holds since $\sum_{j\ge2}j^{-2}=\pi^2/6-1<2/3$.

For a cell $(k,i,\tau)$ with $k\ge2$ let $D_k(i,\tau)$ be the indicator of the event that, at
time $\tau\beta_k$, every cube $S_{k-1}(j)\subseteq U_k(i)$ contains at least
$(1-\varepsilon_k)\lambda_0\,\mu(S_{k-1}(j))$ particles. For $k=1$ let $D_1(i,\tau)$ be the
indicator of the event $\Est(i,\tau)$. Next, let $(k,i,\tau)$ be a cell with $k\ge1$ and let
$(k+1,i',\tau')$ be its parent. We call the family of the particles that are in the box
$U_{k+1}(i')$ at time $\tau'\beta_{k+1}$ the \emph{subsystem} of the cell $(k,i,\tau)$, and we
define $\Dsub_k(i,\tau)$ in the same way as $D_k(i,\tau)$, but with the subsystem in place of the
family of all particles. That is, for $k\ge2$ only the particles of the subsystem are counted,
and for $k=1$ we take the indicator of the event that $\Est(i,\tau)$ holds for the subsystem.
Since the events $\Est(i,\tau)$ are increasing, we have that
\begin{equation}
\label{eq:subleq}
  \Dsub_k(i,\tau)\ \le\ D_k(i,\tau)\qquad\text{for every cell }(k,i,\tau) .
\end{equation}
Fix a largest scale $\kappa\ge2$. We put $A_\kappa(i,\tau)=D_\kappa(i,\tau)$, and for
$1\le k\le\kappa-1$ and a cell $(k,i,\tau)$ with parent $(k+1,i',\tau')$ we put
\[
  A_k(i,\tau)\ =\ \max\big\{\Dsub_k(i,\tau),\ 1-D_{k+1}(i',\tau')\big\} .
\]
So $A_k(i,\tau)=0$ means that the parent of the cell has enough particles, while the cell
itself does not have enough particles (for $k\ge2$) or its event fails (for $k=1$) when only the
particles of the subsystem are taken into account. For a cell $c=(k,i,\tau)$ we also write $A_k(c)$ for $A_k(i,\tau)$, and we say
that $c$ is \emph{multi-scale bad} if $A_k(c)=0$. The indicators with $k<\kappa$ do not depend
on $\kappa$. These indicators take the place of the indicators of \cite[Section 4.2]{GS19b}.
They are simpler, because we will compare only cells of the same scale.

\begin{lemma}
\label{lem:ancestry}
If a cell $x$ of scale $1$ is bad, then $A_k(a_k(x))=0$ for at least one
$k\in\{1,\dots,\kappa\}$.
\end{lemma}

\begin{proof}
Write $c_k=a_k(x)$, so that $c_{k+1}$ is the parent of $c_k$, and note that $D_1(c_1)=0$ since
$x$ is bad. Suppose first that $D_{k+1}(c_{k+1})=1$ for some $k\le\kappa-1$, and let $k$ be the
smallest such number. Then $D_k(c_k)=0$, for $k=1$ since $x$ is bad and for $k\ge2$ by the
choice of $k$. By \eqref{eq:subleq} we have that $\Dsub_k(c_k)=0$, and hence $A_k(c_k)=0$. If
there is no such $k$, then $D_\kappa(c_\kappa)=0$, that is, $A_\kappa(c_\kappa)=0$.
\end{proof}

\subsection{A mixing estimate}
\label{sec:mixing}

We now fix the integers $L$ and $m$. Let $c_1,c_2,c_3,C_4$ and $\theta$ be as in
\cref{lem:rw}, and for $k\ge1$ put $R_k=\max\{1,(c_2^{-1}\log(4c_1/\delta_k))^{1/2}\}$. Then
\begin{equation}
\label{eq:Rk}
  c_1\exp\{-c_2R_k^2\}\ \le\ \frac{\delta_k}4\qquad\text{and}\qquad R_k\ \le\ C_0\,(k+1) ,
\end{equation}
where $C_0=(1+c_2^{-1}(2+\log(128c_1/\varepsilon)))^{1/2}$. For the second inequality we use
that $4c_1/\delta_k=128c_1(k+1)^2/\varepsilon$ and that $\log(k+1)\le(k+1)^2$. We put
\[
  L\ =\ \max\big\{\eta+1,\ \big\lceil2C_0\sqrt{2v}\,\big\rceil+1\big\} ,
\]
and we let $m$ be the smallest integer such that
\begin{equation}
\label{eq:mcond}
  m\ge2L,\qquad m^2\ge\eta,\qquad \sqrt v\,m\ge\max\{2d,\,c_3C_0\},\qquad
  m^\theta\ \ge\ \frac{128\,C_5\,C_0^d}{\varepsilon\,v^{\theta/2}} ,
\end{equation}
where $C_5=2d^{1+\theta}4^dC_MC_4$. So $L$ and $m$ depend only on $d$, $C_M$, $\varepsilon$,
$\eta$ and $v$.

The next lemma is the reason for the choice of the scales. It states that the particles of a
cube of scale $k$, wherever they are inside the cube, are spread out almost according to the
stationary measure after a time of order $\beta_{k+1}$.

\begin{lemma}
\label{lem:mixing}
Let $k\ge1$, let $(k,i,\tau)$ be a cell with parent $(k+1,i',\tau')$, and put
$t=\tau\beta_k-\tau'\beta_{k+1}$. Let $\cT$ be the set of the cubes of scale $k$ that are
contained in $U_{k+1}(i')$, and for $T\in\cT$ and $y\in\Z^d$ let $h_T(y)=\min_{x\in T}p_t(x,y)$.
Then
\[
  \sum_{T\in\cT}\mu(T)\,h_T(y)\ \ge\ (1-\delta_k)\,\mu_y\qquad\text{for every }y\in U_k(i) .
\]
\end{lemma}

\begin{proof}
By \eqref{eq:parenttime} and \eqref{eq:betak} we have that $\beta_{k+1}\le t<2\beta_{k+1}$ and
$\beta_{k+1}=vm^2(k+1)^{8/\Theta}\ell_k^2$. Since $\ell_k\ge1$ and $4/\Theta\ge1$, the third
condition in \eqref{eq:mcond} gives that
\begin{equation}
\label{eq:sqrtt}
  \sqrt t\ \ge\ \sqrt v\,m\,(k+1)^{4/\Theta}\,\ell_k\ \ge\ \max\big\{2d\,\ell_k,\ c_3C_0(k+1)\big\} ,
\end{equation}
and in particular $t\ge4$. Fix $y\in U_k(i)$, write $R=R_k$, and let $\cT_y$ be the set of the
cubes of scale $k$ that contain a site $x$ with $\|x-y\|_\infty\le R\sqrt t$.

We first show that $\cT_y\subseteq\cT$. All sites of a cube in $\cT_y$ are within
$\ell^\infty$-distance $R\sqrt t+\ell_k$ of $y$. On the other hand, $S_k(i)\subseteq S_{k+1}(i')$,
so every point within $\ell^\infty$-distance $L(\ell_{k+1}-\ell_k)$ of $U_k(i)$ belongs to
$U_{k+1}(i')$. By \eqref{eq:Rk}, since $t<2\beta_{k+1}$ and $a\ge4/\Theta+1$,
\[
  R\sqrt t\ \le\ C_0(k+1)\sqrt{2v}\,m\,(k+1)^{4/\Theta}\,\ell_k
  \ =\ C_0\sqrt{2v}\,(k+1)^{1+4/\Theta-a}\,\ell_{k+1}\ \le\ C_0\sqrt{2v}\,\ell_{k+1} ,
\]
and $\ell_k\le\ell_{k+1}/2$. Hence, by the choice of $L$,
\[
  R\sqrt t+\ell_k\ \le\ \Big(C_0\sqrt{2v}+\frac12\Big)\ell_{k+1}\ \le\ \frac L2\,\ell_{k+1}\ \le\
  L(\ell_{k+1}-\ell_k) ,
\]
and so every cube in $\cT_y$ is contained in $U_{k+1}(i')$.

Next, let $T\in\cT_y$ and $x,x'\in T$ with $x\ne x'$. Then $1\le\|x-x'\|_1\le d\ell_k\le\sqrt t/2$
by \eqref{eq:sqrtt}, so \cref{lem:rw}(ii) gives that
$p_t(x,y)-h_T(y)\le C_4\mu_yt^{-d/2}(d\ell_k/\sqrt t)^\theta$ for every $x\in T$. Therefore,
\[
  \sum_{T\in\cT}\mu(T)h_T(y)\ \ge\ \sum_{T\in\cT_y}\sum_{x\in T}\mu_xp_t(x,y)
  \ -\ C_4\,\mu_y\,t^{-d/2}\Big(\frac{d\ell_k}{\sqrt t}\Big)^{\theta}\sum_{T\in\cT_y}\mu(T) .
\]
The first sum on the right-hand side is at least
$\sum_{x:\|x-y\|_\infty\le R\sqrt t}\mu_xp_t(x,y)$. By reversibility this equals
$\mu_y\Prob_y[\|X_t-y\|_\infty\le R\sqrt t]$, which is at least $\mu_y(1-\delta_k/4)$ by
\cref{lem:rw}(i) and \eqref{eq:Rk}; here $t\ge c_3R\sqrt t$ by \eqref{eq:sqrtt} and
\eqref{eq:Rk}. For the second sum, the cubes in $\cT_y$ are disjoint and all their sites are
within $\ell^\infty$-distance $R\sqrt t+\ell_k$ of $y$, and $2\ell_k+1\le2R\sqrt t$ by
\eqref{eq:sqrtt}. So $\sum_{T\in\cT_y}\mu(T)\le2dC_M(4R\sqrt t)^d$, and the term that is
subtracted is at most
\[
  C_5\,\mu_y\,R^d\Big(\frac{\ell_k}{\sqrt t}\Big)^{\theta}\ \le\
  C_5\,\mu_y\,C_0^d\,(k+1)^{d-4\theta/\Theta}\,v^{-\theta/2}\,m^{-\theta}\ \le\
  \frac{\varepsilon}{128\,(k+1)^2}\,\mu_y\ =\ \frac{\delta_k}4\,\mu_y ,
\]
where we used \eqref{eq:Rk}, \eqref{eq:sqrtt}, that $4\theta/\Theta\ge d+2$, and the last
condition in \eqref{eq:mcond}. Combined, this gives the claim.
\end{proof}

\subsection{The probability estimates}

Let $\alpha$ be as in \eqref{eq:alpha} and put
\begin{equation}
\label{eq:psi}
  \psi_1=\alpha,\qquad \psi_k=\frac{\varepsilon^2\lambda_0\,\ell_{k-1}^d}{(k+1)^4}
  \quad\text{for }k\ge2 ,
\end{equation}
as in \cite[(22)]{GS19b}. We will use several times that
\begin{equation}
\label{eq:psilower}
  \psi_k\ \ge\ \frac{\alpha\,k}{162}\quad\text{for every }k\ge1\qquad\text{and}\qquad
  \psi_k\ \ge\ \frac{\alpha\,m^{k-2}\,k}{24}\quad\text{for every }k\ge3 .
\end{equation}
Indeed, put $x_k=\ell_{k-1}/\ell$, so that $x_1=1/m$ and $x_k=m^{k-2}((k-1)!)^a$ for $k\ge2$.
Since $\varepsilon^2\lambda_0\ell^d\ge C_M\alpha\ge\alpha$, we have that
$\psi_k\ge\alpha x_k^d/(k+1)^4$ for $k\ge2$. For $k=2$ this is $\alpha/81$. For $k\ge3$ we use
that $a\ge5$, which gives $x_k^d\ge m^{k-2}((k-1)!)^5\ge m^{k-2}(k+1)^4k/24$.

We assume that the particles carry labels which are independent and uniformly distributed on
$[0,1]$, and independent of the trajectories. For $s\in\R$ let $\cG_s$ be the $\sigma$-field
generated by the point process of the labelled trajectories restricted to the time interval
$(-\infty,s]$. By the Markov property, conditionally on $\cG_s$ the particles move after time $s$
as independent random walks started from their positions at time $s$. We also recall the
Chernoff bounds for a Poisson random variable $P$ with mean $\lambda'$ \cite[Lemma A.1]{GS19b}:
for $0<x<1$ we have that $\Prob[P<(1-x)\lambda']<\exp\{-\lambda'x^2/2\}$ and
$\Prob[P>(1+x)\lambda']<\exp\{-\lambda'x^2/4\}$.

\begin{lemma}
\label{lem:onecell}
There are a constant $c_6\in(0,1]$, which depends only on $d$, $C_M$ and $\varepsilon$, and a
number $\alpha_2$, which depends only on $d$, $C_M$, $\varepsilon$, $\eta$ and $v$, such that the
following holds whenever $\alpha\ge\alpha_2$, for every $\kappa\ge2$.
\begin{enumerate}[(i)]
\item For every cell $(\kappa,i,\tau)$ of scale $\kappa$ we have that
  $\Prob[A_\kappa(i,\tau)=0]\le\exp\{-c_6\psi_\kappa\}$.
\item For every $k\le\kappa-1$ and every cell $(k,i,\tau)$ with parent $(k+1,i',\tau')$ we have
  that, almost surely,
  \[
    \Prob\big[A_k(i,\tau)=0\ \big|\ \cG_{\tau'\beta_{k+1}}\big]\ \le\ \exp\{-c_6\psi_k\} .
  \]
\end{enumerate}
\end{lemma}

\begin{proof}
Put $c_5=d(1-\varepsilon)/(2^{d+11}C_M)$. We show that in (i), and in (ii) for every
$k\le\kappa-1$, the probability in question is at most
\begin{equation}
\label{eq:rawbound}
  2\big((2L+1)\,m\,(k+1)^a\big)^d\exp\Big\{-\frac{c_5}{16}\,\psi_k\Big\} ,
\end{equation}
with $k=\kappa$ in (i). This gives the lemma with $c_6=c_5/32$ and
$\alpha_2=162\,(\log2+d\log((2L+1)m)+ad)/c_6$. Indeed, the logarithm of the factor in front of
the exponential is at most $k(\log2+d\log((2L+1)m)+ad)$, and for $\alpha\ge\alpha_2$ this is at
most $c_6\alpha k/162\le c_6\psi_k$ by \eqref{eq:psilower}.

\emph{Proof of} (i). By stationarity, the numbers of particles at time $\tau\beta_\kappa$ in the
cubes $S_{\kappa-1}(j)\subseteq U_\kappa(i)$ are Poisson random variables with means
$\lambda_0\mu(S_{\kappa-1}(j))$. There are $((2L+1)m\kappa^a)^d$ such cubes. By the Chernoff
bound, \eqref{eq:deltak} and \eqref{eq:cubesize}, each of them contains fewer than
$(1-\varepsilon_\kappa)\lambda_0\mu(S_{\kappa-1}(j))$ particles with probability at most
\[
  \exp\Big\{-\frac{\varepsilon_\kappa^2}2\,\lambda_0\,\mu(S_{\kappa-1}(j))\Big\}\ \le\
  \exp\Big\{-\frac{d}{9\cdot2^d\,C_M}\,\varepsilon^2\lambda_0\,\ell_{\kappa-1}^d\Big\}\ \le\
  \exp\{-c_5\psi_\kappa\} .
\]
A union bound gives \eqref{eq:rawbound}.

\emph{Proof of} (ii)\emph{: a coupling.} Fix $k\le\kappa-1$ and a cell $(k,i,\tau)$ with parent
$(k+1,i',\tau')$, and write $s'=\tau'\beta_{k+1}$, $s=\tau\beta_k$, $t=s-s'$ and
$\delta=\delta_k$. The event $\{D_{k+1}(i',\tau')=1\}$ belongs to $\cG_{s'}$, and
$A_k(i,\tau)=1$ on its complement. So we work on this event and conditionally on $\cG_{s'}$. Let
$\cT$ and $h_T$ be as in \cref{lem:mixing}. Since $D_{k+1}(i',\tau')=1$, every cube $T\in\cT$
contains at time $s'$ at least
\[
  n_T\ :=\ \big\lceil(1-\varepsilon_{k+1})\lambda_0\,\mu(T)\big\rceil
\]
particles. In every $T\in\cT$ we select the $n_T$ particles with the smallest labels among
them, and we number them from $1$ to $n_T$ in the order of their labels. This selection depends
only on $\cG_{s'}$. All selected particles belong
to the subsystem of the cell $(k,i,\tau)$. Let $x_{T,j}\in T$ be the position at time $s'$ of the
$j$th selected particle of $T$, and $Z_{T,j}$ its position at time $s$. Given $\cG_{s'}$, the
$Z_{T,j}$ are independent and $\Prob[Z_{T,j}=y\mid\cG_{s'}]=p_t(x_{T,j},y)\ge h_T(y)$. We now mark
some of the selected particles. Independently for each $(T,j)$, given that $Z_{T,j}=y$, the
particle is \emph{marked} with probability $h_T(y)/p_t(x_{T,j},y)$. Then
\[
  \Prob\big[Z_{T,j}=y\text{ and the particle is marked}\ \big|\ \cG_{s'}\big]\ =\ h_T(y) ,
\]
which does not depend on $j$. Hence, for a fixed $T$, the positions of the marked particles
among those numbered $1,\dots,K$ are, for each $K\le n_T$, distributed as the marked points among
$K$ independent trials, in each of which a point is placed at $y$ and marked with probability
$h_T(y)$. Let now $(K_T)_{T\in\cT}$ be independent Poisson random variables with means
$(1-\delta)n_T$, independent of everything else, and let
\[
  \cO\ =\ \bigcup_{T\in\cT}\{K_T>n_T\} .
\]
For every $T$ we continue the sequence of the selected particles beyond $n_T$ by further
independent trials of the same kind, and we treat their points as additional particles, which
move after time $s$ as independent random walks. Let $\Xi$ be the family of the marked
particles, selected or additional, whose number is at most $K_T$, where $T$ is the cube of the
particle. A Poisson number of independent marked trials gives a Poisson point process. So,
conditionally on $\cG_{s'}$, the positions at time $s$ of the particles of $\Xi$ form a Poisson
point process on $\Z^d$ with intensity $\varrho(y)=\sum_{T\in\cT}(1-\delta)n_Th_T(y)$. On the
complement of $\cO$ no additional particle is used, so every particle of $\Xi$ is a selected
particle. By
\cref{lem:mixing}, \eqref{eq:deltak} and the definition of $n_T$, for every $y\in U_k(i)$
\begin{equation}
\label{eq:intensity}
  \varrho(y)\ \ge\ (1-\delta)^2(1-\varepsilon_{k+1})\,\lambda_0\mu_y\ \ge\
  (1-\varepsilon_{k+1}-2\delta)\,\lambda_0\mu_y\ =\ (1-\varepsilon_k+30\delta)\,\lambda_0\mu_y .
\end{equation}
By the Chernoff bound with $x=\delta/(1-\delta)$, by \eqref{eq:deltak} and by
\eqref{eq:cubesize},
\begin{equation}
\label{eq:overflow}
  \Prob[\cO\mid\cG_{s'}]\ \le\ \sum_{T\in\cT}\exp\Big\{-\frac{\delta^2n_T}4\Big\}\ \le\
  \big((2L+1)\,m\,(k+1)^a\big)^d\exp\Big\{-c_5\,\frac{\varepsilon^2\lambda_0\,\ell_k^d}{(k+1)^4}\Big\} ,
\end{equation}
since $n_T\ge(1-\varepsilon)\lambda_0\mu(T)$ and $\cT$ consists of $((2L+1)m(k+1)^a)^d$ cubes. To
summarise, conditionally on $\cG_{s'}$ the positions at time $s$ of the particles of $\Xi$ form
a Poisson point process whose intensity $\varrho$ satisfies \eqref{eq:intensity} on $U_k(i)$,
and on the complement of $\cO$ every particle of $\Xi$ belongs to the subsystem. In both cases
below we use this in the form
\[
  \Prob\big[\Dsub_k(i,\tau)=0\ \big|\ \cG_{s'}\big]\ \le\ \Prob[\cO\mid\cG_{s'}]
  +\Prob\big[\text{the test fails for }\Xi\ \big|\ \cG_{s'}\big] ,
\]
where the test is the condition in the definition of $D_k(i,\tau)$, and for $k=1$ it is applied
to a subfamily of $\Xi$. The last probability is computed under the Poisson law of $\Xi$, and
not conditionally on the complement of $\cO$.

\emph{Proof of} (ii) \emph{for} $k\ge2$. If $\Dsub_k(i,\tau)=0$, then some cube
$T'=S_{k-1}(j)\subseteq U_k(i)$ contains at time $s$ fewer than
$(1-\varepsilon_k)\lambda_0\mu(T')$ particles of the subsystem, and on the complement of $\cO$
also fewer than this number of particles of $\Xi$. Conditionally on $\cG_{s'}$, the number of
particles of $\Xi$ in $T'$ at time $s$ is a Poisson random variable whose mean is at least $(1-\varepsilon_k+30\delta)\lambda_0\mu(T')$ by
\eqref{eq:intensity}. Since $30\delta\le\varepsilon_k$, the Chernoff bound and
\eqref{eq:cubesize} give that this has probability at most
\[
  \exp\big\{-450\,\delta^2\lambda_0\,\mu(T')\big\}\ \le\
  \exp\Big\{-\frac{900\,d}{2^{d+10}\,C_M}\,\psi_k\Big\}\ \le\ \exp\{-c_5\psi_k\} .
\]
There are $((2L+1)mk^a)^d$ cubes $T'$, and $\varepsilon^2\lambda_0\ell_k^d/(k+1)^4\ge\psi_k$.
Together with \eqref{eq:overflow} this gives \eqref{eq:rawbound}.

\emph{Proof of} (ii) \emph{for} $k=1$. Now $s=\tau\beta$, and $\Dsub_1(i,\tau)=0$ means that
$\Est(i,\tau)$ fails for the subsystem. Given $\cG_{s'}$, the choice of the marked particles and
of $\Xi$ uses only the positions of the selected particles at time $s$ and independent auxiliary
randomness. So it gives no information on the motion of these particles after time $s$ beyond
their positions at time $s$, and by the Markov property the particles of $\Xi$ move after time
$s$ as independent random walks. Consider
the particles of $\Xi$ that are in the super-cube $i$ at time $s$. The super-cube is contained in
$U_1(i)$, so by \eqref{eq:intensity} their positions form a Poisson point process with intensity
$\varrho(y)\ge(1-\frac78\varepsilon)\lambda_0\mu_y$. Let $q(y)$ be the left-hand side of
\eqref{eq:conf} for $x=y$, so that $q(y)\ge1-\varepsilon/8$, and note that
\[
  \varrho(y)\,q(y)\ \ge\ \Big(1-\frac78\varepsilon\Big)\Big(1-\frac18\varepsilon\Big)\lambda_0\mu_y
  \ \ge\ (1-\varepsilon)\,\lambda_0\mu_y .
\]
We keep a particle of $\Xi$ that is at a site $y$ of the super-cube at time $s$ if it has
displacement inside $Q_{w\ell}$ during $[s,s+\eta\beta]$ and, in addition, an independent trial
with success probability $(1-\varepsilon)\lambda_0\mu_y/(\varrho(y)q(y))$ succeeds. The particles
that we keep form at time $s$ a Poisson point process of intensity $(1-\varepsilon)\lambda$ on
the super-cube, and they move during the super-interval as independent random walks conditioned
to have displacement inside $Q_{w\ell}$. This is the law in the definition of $\nu_{i,\tau}$, so
$\Est(i,\tau)$ fails for the family of the particles that we keep with probability
$1-\nu_{i,\tau}\le e^{-\alpha}$. On the complement of $\cO$ these particles belong to the
subsystem, and $\Est(i,\tau)$ is increasing. Hence, by \eqref{eq:overflow},
\[
  \Prob\big[\Dsub_1(i,\tau)=0\ \big|\ \cG_{s'}\big]\ \le\
  \big((2L+1)\,m\,2^a\big)^d\exp\Big\{-\frac{c_5}{16}\,\varepsilon^2\lambda_0\ell^d\Big\}+e^{-\alpha} ,
\]
which is at most \eqref{eq:rawbound} with $k=1$, since
$\varepsilon^2\lambda_0\ell^d\ge\alpha=\psi_1$ and $c_5\le1$.
\end{proof}

If the particles of the super-cube are not conditioned in the definition of $\nu_{i,\tau}$, as in
\cref{rem:unconditioned}, then in the last step we keep a particle if the independent trial with
success probability $(1-\varepsilon)\lambda_0\mu_y/\varrho(y)$ succeeds, and \eqref{eq:conf} is
not needed.

\begin{lemma}
\label{lem:prob}
Let $c=c_6/3$ and let $\alpha_2$ be as in \cref{lem:onecell}, and assume that
$\alpha\ge\alpha_2$. Then the following holds for every $\kappa\ge2$.
\begin{enumerate}[(i)]
\item For every cell $(\kappa,i,\tau)$ of scale $\kappa$ we have that
  $\Prob[A_\kappa(i,\tau)=0]\le\exp\{-c\psi_\kappa\}$.
\item For every $k\le\kappa-1$ and every finite family of mutually well separated cells
  $(k,i_j,\tau_j)$, $1\le j\le z$, of scale $k$, we have that
  \[
    \Prob\Big[\bigcap_{j=1}^z\big\{A_{k}(i_j,\tau_j)=0\big\}\Big]\ \le\
    \exp\{-c\,z\,\psi_{k}\} .
  \]
\end{enumerate}
\end{lemma}

\begin{proof}
Part (i) is \cref{lem:onecell}(i). For part (ii) let $(k+1,i'_j,\tau'_j)$ be the parent of the
$j$th cell. There is a residue $\iota\in\{0,1,2\}$ such that the set $J$ of all $j$ with
$\tau'_j\equiv\iota$ modulo $3$ has at least $z/3$ elements. Let $g_1<g_2<\dots<g_q$ be the
distinct values of $\tau'_j$, $j\in J$, let $J_p$ be the set of all $j\in J$ with $\tau'_j=g_p$,
and put $s_p=g_p\beta_{k+1}$. We claim that for every $p$
\begin{equation}
\label{eq:group}
  \Prob\Big[\bigcap_{j\in J_p}\big\{A_k(i_j,\tau_j)=0\big\}\ \Big|\ \cG_{s_p}\Big]\ \le\
  \exp\{-c_6\,|J_p|\,\psi_k\}
\end{equation}
almost surely, and that the event in \eqref{eq:group} belongs to $\cG_{s_p+3\beta_{k+1}}$. Since
$s_{p+1}\ge s_p+3\beta_{k+1}$, the claim and induction on $q$ give that the probability in (ii)
is at most $\exp\{-c_6|J|\psi_k\}\le\exp\{-cz\psi_k\}$.

For the claim, let $j\in J_p$. The indicator $D_{k+1}(i'_j,\tau'_j)$ is measurable with respect
to $\cG_{s_p}$, and $\Dsub_k(i_j,\tau_j)$ is determined by $\cG_{s_p}$ and the trajectories of the
particles of the subsystem of the $j$th cell after time $s_p$. For $k\ge2$ it depends on them up
to time $\tau_j\beta_k<s_p+2\beta_{k+1}$ by \eqref{eq:parenttime}, and for $k=1$ up to time
$(\tau_j+\eta)\beta<s_p+3\beta_2$, since $\eta\beta\le m^2\beta\le\beta_2$. This gives the
measurability. Next, two distinct $j,j'\in J_p$ have the same $\tau'_j=\tau'_{j'}$, so
$\|i'_j-i'_{j'}\|_\infty>m\ge2L$ since the cells are well separated. Hence the boxes
$U_{k+1}(i'_j)$ and $U_{k+1}(i'_{j'})$ are disjoint, and the subsystems of the two cells have no
particle in common. So, given $\cG_{s_p}$, the trajectories after time $s_p$ of the particles of
the subsystems of the cells $j\in J_p$ are independent families, and the events
$\{A_k(i_j,\tau_j)=0\}$, $j\in J_p$, are conditionally independent. Each has conditional
probability at most $\exp\{-c_6\psi_k\}$ by \cref{lem:onecell}(ii), which gives \eqref{eq:group}.
\end{proof}

\begin{remark}
\label{rem:est32}
We give the computation for the claim in \cref{sec:background} that the estimate
\eqref{eq:est32} fails for $d=1$. The side lengths $\ell_k$ and the weights $\psi_k$ of
\cite{GS19b} are the ones defined above; see \eqref{eq:psi}. In the proof of \cite[Lemma 5.5]{GS19b} the quantity
$H_k$ is $(3m+1)m^k((k+1)!)^a$, and the estimate \cite[(32)]{GS19b} states that
$\tilde C\log(H/z)\le\frac1z\sum_{j=1}^{z}\psi_{k_j}$ for a path of $z$ cells with scales
$k_1,\dots,k_z$, where $H=\sum_{j=1}^{z-1}H_{k_j}$. For $d=1$ and $k\ge2$ we have that
$\ell_{k-1}=\ell\,m^{k-2}((k-1)!)^a$, and hence
\[
  \frac{\psi_k}{H_k}\ =\ \frac{\varepsilon^2\lambda_0\,\ell}{(3m+1)\,m^2\,(k+1)^4\,(k(k+1))^a}
  \ \longrightarrow\ 0\qquad\text{as }k\to\infty .
\]
Let $K$ be so large that $\psi_K\ge\psi_2$, and consider the scales $k_1=K$ and
$k_2=\dots=k_z=2$ with $z=1+\lfloor\psi_K/\psi_2\rfloor$. Then the right-hand side of the
estimate is at most $2\psi_K/z\le2\psi_2$, whereas
$H/z\ge H_K/z\ge H_K\psi_2/(2\psi_K)$, which tends to infinity as $K\to\infty$ by the display
above. So for fixed values of the parameters the estimate fails if $K$ is large enough.
\end{remark}

\section{A count at a single scale}
\label{sec:count}

Throughout this section we assume that $\alpha\ge\max\{1,\alpha_2\}$, and $c$ denotes the
constant of \cref{lem:prob}. Recall that the cells of scale $1$ are identified with the points
of $\Z^{d+1}$.

\subsection{Assigned ancestors}

Recall from \cref{sec:events} that the indicators $A_k$ with $k<\kappa$ do not depend on the
largest scale $\kappa$. In this section we do not fix a largest scale, and we use these
indicators for every $k\ge1$. That is, for a cell $(k,i,\tau)$ with parent $(k+1,i',\tau')$ we
let
\[
  A_k(i,\tau)\ =\ \max\big\{\Dsub_k(i,\tau),\ 1-D_{k+1}(i',\tau')\big\} ,
\]
and we say that the cell is multi-scale bad if $A_k(i,\tau)=0$. By \cref{lem:prob}(ii) with
$\kappa=k+1$, for every $k\ge1$ and every family of $z$ mutually well separated cells of scale
$k$, the probability that all of them are multi-scale bad is at most $\exp\{-cz\psi_k\}$.

\begin{lemma}
\label{lem:assigned}
Almost surely, for every bad cell $x$ of scale $1$ there is $k\ge1$ such that the ancestor
$a_k(x)$ is multi-scale bad.
\end{lemma}

\begin{proof}
Let $x$ be a cell of scale $1$. For $j\ge2$ the indicator $D_j(a_j(x))$ is the indicator
$A_j(a_j(x))$ of \cref{sec:events} for the largest scale $\kappa=j$. So by
\cref{lem:onecell}(i) and \eqref{eq:psilower},
\[
  \sum_{j\ge2}\Prob\big[D_j(a_j(x))=0\big]\ \le\ \sum_{j\ge2}\exp\{-c_6\psi_j\}\ \le\
  \sum_{j\ge2}\exp\Big\{-\frac{c_6\,\alpha\,j}{162}\Big\}\ <\ \infty .
\]
By the Borel--Cantelli lemma, almost surely there is $\kappa\ge2$ with $D_\kappa(a_\kappa(x))=1$,
and this holds for all cells $x$ of scale $1$ simultaneously. Let now $x$ be bad, and let
$\kappa$ be such a number. By \cref{lem:ancestry} with this $\kappa$ as the largest scale, there
is $k\le\kappa$ such that the indicator $A_k(a_k(x))$ of \cref{sec:events} vanishes. Here
$k\ne\kappa$, since for the largest scale this indicator is $D_\kappa(a_\kappa(x))=1$. For
$k\le\kappa-1$ it is the indicator $A_k(a_k(x))$ defined above, so $a_k(x)$ is multi-scale bad.
\end{proof}

From now on we work on the event of probability one on which the conclusion of
\cref{lem:assigned} holds. For a bad cell $x$ of scale $1$ let $k(x)$ be the smallest $k\ge1$
such that $a_k(x)$ is multi-scale bad. We call $a_{k(x)}(x)$ the \emph{assigned ancestor} of $x$
and $k(x)$ its scale. For $k\ge1$ let
\begin{equation}
\label{eq:Deltak}
  \Delta_k\ :=\ \max\Big\{\frac{\ell_k}{\ell},\ \frac{\beta_k}{\beta}\Big\} .
\end{equation}
By the proof of \cref{lem:desc}, the cells of scale $1$ with a given ancestor of scale $k$ form
a product of sets of $\ell_k/\ell$ consecutive integers in the spatial coordinates and of a set
of $\beta_k/\beta$ consecutive integers in the time coordinate.
Hence
\begin{equation}
\label{eq:diam}
  \|x-x'\|_\infty\ \le\ \Delta_k-1\qquad\text{whenever }a_k(x)=a_k(x') ,
\end{equation}
and $1\le\Delta_k\le N_k$ by \eqref{eq:Nk}.

\subsection{Strings and chains}

The count is in terms of the following objects.

\begin{definition}
\label{def:string}
Let $N\ge1$ and $B\ge0$ be integers and let $u$ be a cell of scale $1$. An \emph{$(N,B)$-string
from $u$} is a sequence $x_1,\dots,x_N$ of distinct cells of scale $1$ for which there are
integers $n_0,\dots,n_{N-1}\ge0$ with $n_0+\dots+n_{N-1}\le B$ such that
\[
  \|x_1-u\|_\infty\le n_0\qquad\text{and}\qquad \|x_{s+1}-x_s\|_\infty\le n_s\quad
  \text{for }1\le s\le N-1 .
\]
\end{definition}

\begin{definition}
\label{def:chain}
Let $k,z\ge1$ and $B\ge0$ be integers and let $u$ be a cell of scale $1$. A
\emph{$(k,z,B)$-chain from $u$} is a sequence $c_1,\dots,c_z$ of mutually well separated cells of
scale $k$ for which there is a $(z,B)$-string $x_1,\dots,x_z$ from $u$ with $a_k(x_s)=c_s$ for
all $s$. The chain is \emph{multi-scale bad} if all its cells are multi-scale bad.
\end{definition}

Let $w_k=6/(\pi^2k^2)$, so that $\sum_{k\ge1}w_k=1$, and recall $N_k$ and $M_k$ from
\eqref{eq:Nk} and \eqref{eq:Mk}.

\begin{lemma}
\label{lem:number}
Let $k,z\ge1$ and $B\ge0$, and let $u$ be a cell of scale $1$. The number of $(k,z,B)$-chains
from $u$ is at most
\[
  \Big[3e\Big(\frac Bz+1\Big)\Big]^{(d+1)z} .
\]
\end{lemma}

\begin{proof}
Let $c_1,\dots,c_z$ be a $(k,z,B)$-chain from $u$, with a string $x_1,\dots,x_z$ and integers
$n_0,\dots,n_{z-1}$ as in \cref{def:string,def:chain}. Let $j_s\in\Z^{d+1}$ be the index of
$c_s$, and let $j_0$ be the index of $a_k(u)$. By \cref{lem:desc} we have that
$\|j_{s+1}-j_s\|_\infty\le n_s+1$ for $0\le s\le z-1$. Fix one of the $d+1$ coordinates and let
$\delta_s\in\Z$ be this coordinate of $j_{s+1}-j_s$. Then $e_s:=(|\delta_s|-1)_+$ satisfies
$e_0+\dots+e_{z-1}\le B$. The number of sequences of $z$ non-negative integers with sum at most
$B$ is $\binom{B+z}{z}\le(e(B+z)/z)^z$, and for a given value of $e_s$ there are at most three
values of $\delta_s$. Hence there are at most $[3e(B/z+1)]^z$ possibilities for the sequence
$(\delta_s)$ in this coordinate. The chain is determined by the sequences in the $d+1$
coordinates, which gives the claim.
\end{proof}

We can now bound the probability that a multi-scale bad chain exists. The bound requires that
the weight of a cell is larger than the logarithm of the number of choices per cell, in the
following form:
\begin{equation}
\label{eq:E}
  (d+1)\log\Big(3e\Big(\frac{24M_kN_k}{w_k}+1\Big)\Big)\ \le\ \frac c2\,\psi_k
  \qquad\text{for every }k\ge1 .
\end{equation}

\begin{lemma}
\label{lem:Eholds}
There is a number $\alpha_1$, depending only on $m,a,d,\Theta$ and $c$, such that \eqref{eq:E}
holds whenever $\alpha\ge\alpha_1$.
\end{lemma}

\begin{proof}
Let $x_k=\ell_{k-1}/\ell$ be as in the proof of \eqref{eq:psilower}. Since
$\ell_k/\ell=mk^ax_k$ and $\beta_k/\beta=m^2x_k^2k^{8/\Theta}$ by \eqref{eq:betak}, we have that
\begin{equation}
\label{eq:Nkx}
  N_k\ =\ m^{d+2}\,k^{ad+8/\Theta}\,x_k^{d+2}\qquad\text{for every }k\ge1 ,
\end{equation}
and, using $2m+1\le3m$ and $8/\Theta\le2a$,
\begin{equation}
\label{eq:Mkbound}
  M_k\ =\ 9(2m+1)^d\big(m(k+1)^a\big)^dm^2k^{2a-8/\Theta}(k+1)^{8/\Theta}
  \ \le\ 9\cdot3^d\,m^{2d+2}(k+1)^{ad+2a} .
\end{equation}
Hence the left-hand side of \eqref{eq:E} is at most $C'k\log(mk)$ for every $k\ge1$, with a
constant $C'$ depending only on $a$, $d$ and $\Theta$. On the other hand, by \eqref{eq:psilower}
we have that $\psi_k\ge\alpha k/162$ for every $k$, and $\psi_k\ge\alpha m^{k-2}k/24$ for
$k\ge3$. Since $\log(mk)\le m^{k-2}\log(3m)$ for $k\ge3$, the claim follows with
$\alpha_1=324\,C'\log(3m)/c$.
\end{proof}

\begin{lemma}
\label{lem:chainprob}
Assume \eqref{eq:E}. Let $k,z\ge1$, let $u$ be a cell of scale $1$, and let $B\ge0$ be an integer
with $B\le24\,zM_kN_k/w_k$. Then the probability that there is a multi-scale bad $(k,z,B)$-chain
from $u$ is at most $\exp\{-\frac c2z\psi_k\}$.
\end{lemma}

\begin{proof}
Since $B/z\le24M_kN_k/w_k$, by \cref{lem:number} and \eqref{eq:E} the number of
$(k,z,B)$-chains from $u$ is at most $\exp\{\frac c2z\psi_k\}$. The cells of a chain are mutually
well separated, so each chain is multi-scale bad with probability at most $\exp\{-cz\psi_k\}$. A
union bound gives the claim.
\end{proof}

\subsection{Marked walks}

We now describe the walks to which the count is applied. The d-paths with at least one move are
walks of this kind, see \cref{sec:proofmain}, and so are the walks that we construct in
\cref{sec:proofsurround} from several d-paths.

\begin{definition}
\label{def:walk}
A \emph{marked walk} is a sequence $\zeta_0,\dots,\zeta_n$ of cells of scale $1$, where $n\ge1$,
together with integers $g_0,\dots,g_n$ with $g_n\ge g_0$, such that each step is of one of the
three kinds below. Here the step $i$, for $1\le i\le n$, is the pair $(\zeta_{i-1},\zeta_i)$.
\begin{enumerate}[(a)]
\item A \emph{descending step}, for which $\|\zeta_i-\zeta_{i-1}\|_\infty\le1$ and $g_i=g_{i-1}-1$.
\item A \emph{bridge}, for which $\|\zeta_i-\zeta_{i-1}\|_\infty\le1$ and $g_i=g_{i-1}$.
\item A \emph{marked step}, which carries a bad cell $x_i$ of scale $1$, called its \emph{mark},
  and a sign in $\{+,-\}$. We call the pair of the assigned ancestor of $x_i$ and the sign the
  \emph{key} of the step.
\end{enumerate}
We require that at least one step is marked, that there is a marked step between any two
bridges, and that for all marked steps $i\le i'$ with the same key
\begin{equation}
\label{eq:jump}
  \|x_i-\zeta_{i-1}\|_\infty+\|\zeta_{i'}-x_i\|_\infty\ \le\ \Delta_k\qquad\text{and}\qquad
  g_{i'}-g_{i-1}\ \le\ \Delta_k ,
\end{equation}
where $k$ is the scale of the assigned ancestor in the key.
\end{definition}

The cells of a marked walk need not be distinct. Condition \eqref{eq:jump} states that the part
of the walk from the first to the last marked step with a given key can be replaced by a jump via
the mark of the first of these steps, and that the length of the jump and its increase of $g$ are
at most $\Delta_k$. The next lemma carries this out for all keys.

\begin{lemma}
\label{lem:compress}
Consider a marked walk $\zeta_0,\dots,\zeta_n$. There are $J\ge1$ and marked steps $i_1<\dots<i_J$ with
distinct keys such that the following holds. Let $y_j$ be the mark of the step $i_j$, let $k_j$
be the scale of its assigned ancestor, and put $S=\Delta_{k_1}+\dots+\Delta_{k_J}$. Then
\begin{equation}
\label{eq:walklength}
  \|y_1-\zeta_0\|_\infty+\sum_{j=1}^{J-1}\|y_{j+1}-y_j\|_\infty+\|\zeta_n-y_J\|_\infty\ \le\ 4S .
\end{equation}
\end{lemma}

\begin{proof}
Let $i_1$ be the first marked step. If $i_j$ is defined, let $i'_j\ge i_j$ be the last marked
step with the same key as $i_j$, and let $i_{j+1}$ be the first marked step after $i'_j$, if
there is one. Let $i_1<\dots<i_J$ be the steps that we obtain in this way. Their keys are
distinct, since the key of $i_j$ does not occur after $i'_j$. We call the sets
$\{i_j,i_j+1,\dots,i'_j\}$ \emph{blocks}. Every marked step belongs to a block, so the steps
outside the blocks are descending steps and bridges. Let $n_1$ be the number of the descending
steps outside the blocks and $n_2$ the number of the bridges outside the blocks.

By \eqref{eq:jump} with $i=i_j$ and $i'=i'_j$ we have that $g_{i'_j}-g_{i_j-1}\le\Delta_{k_j}$
for every $j$. We sum these increments of $g$ over the blocks, and add the increments of $g$ over
the steps outside the blocks. This gives that $g_n-g_0\le S-n_1$, and hence $n_1\le S$ since
$g_n\ge g_0$. Next, between two bridges outside the blocks there is a marked step, and the block
of this step lies between the two bridges. Therefore $n_2\le J+1\le2S$, where we used that
$1\le J\le S$ since $\Delta_k\ge1$ for every $k$. Finally, again by \eqref{eq:jump},
\[
  \|y_j-\zeta_{i_j-1}\|_\infty+\|\zeta_{i'_j}-y_j\|_\infty\ \le\ \Delta_{k_j}\qquad\text{for every }j ,
\]
and a step outside the blocks changes the cell by at most $1$ in the norm $\|\cdot\|_\infty$. So
by the triangle inequality along the cells
\[
  \zeta_0,\ \dots,\ \zeta_{i_1-1},\ y_1,\ \zeta_{i'_1},\ \dots,\ \zeta_{i_2-1},\ y_2,\ \zeta_{i'_2},\ \dots,\ \zeta_n
\]
the left-hand side of \eqref{eq:walklength} is at most $n_1+n_2+S\le4S$.
\end{proof}

Recall that $w_k=6/(\pi^2k^2)$, and put
\begin{equation}
\label{eq:Gk}
  G_k\ :=\ \frac{M_k\,\Delta_k}{w_k}\qquad\text{for }k\ge1 .
\end{equation}

\begin{lemma}
\label{lem:walkchain}
Let $r\ge1$ and consider a marked walk $\zeta_0,\dots,\zeta_n$ with $\|\zeta_n-\zeta_0\|_1\ge r$. Then there are
integers $k,z\ge1$ with
\begin{equation}
\label{eq:zG}
  z\,G_k\ \ge\ \frac{r}{8(d+1)}
\end{equation}
and a multi-scale bad $(k,z,\lfloor8zG_k\rfloor)$-chain from $\zeta_0$.
\end{lemma}

\begin{proof}
Let $i_1<\dots<i_J$, $y_j$, $k_j$ and $S$ be as in \cref{lem:compress}. By the triangle
inequality and \eqref{eq:walklength} we have that
$r\le\|\zeta_n-\zeta_0\|_1\le(d+1)\|\zeta_n-\zeta_0\|_\infty\le4(d+1)S$. For $k\ge1$ let $n_k$ be the number of
indices $j$ with $k_j=k$. Then $\sum_kn_k\Delta_k=S$, so there is $k$ with
$n_k\Delta_k\ge w_kS$, and we fix such a $k$. Note that $n_k\ge1$. Since the keys are distinct
and there are two signs, the assigned ancestors of the marks $y_j$ with $k_j=k$ comprise at least
$n_k/2$ distinct cells of scale $k$. We order these cells according to the smallest index $j$
with which they occur. By \cref{lem:sep} this sequence has a subsequence of at least $n_k/(2M_k)$
mutually well separated cells, and we keep the first $z:=\lceil n_k/(2M_k)\rceil$ of them. Let
$c_1,\dots,c_z$ be the cells that we keep, and let $j_1<\dots<j_z$ be the indices with which they
first occur, so that $a_k(y_{j_s})=c_s$ for every $s$. The cells $c_s$ are multi-scale bad by the
definition of the assigned ancestor, and the marks $y_{j_s}$ are distinct, since their ancestors
of scale $k$ are distinct. By the triangle inequality and \eqref{eq:walklength},
\[
  \|y_{j_1}-\zeta_0\|_\infty+\sum_{s=1}^{z-1}\|y_{j_{s+1}}-y_{j_s}\|_\infty\ \le\ 4S\ \le\
  \frac{4\,n_k\Delta_k}{w_k}\ \le\ \frac{8\,zM_k\Delta_k}{w_k}\ =\ 8zG_k ,
\]
where we used that $n_k\le2M_kz$. The left-hand side is an integer, so $y_{j_1},\dots,y_{j_z}$ is
a $(z,\lfloor8zG_k\rfloor)$-string from $\zeta_0$, and $c_1,\dots,c_z$ is a multi-scale bad
$(k,z,\lfloor8zG_k\rfloor)$-chain from $\zeta_0$. Finally,
$zG_k\ge n_k\Delta_k/(2w_k)\ge S/2\ge r/(8(d+1))$.
\end{proof}

\subsection{The bound}

Recall the functions $\Phi_d$ from \cref{sec:results}, which depend on a number $C\ge1$.

\begin{proposition}
\label{prop:chains}
There are numbers $\alpha_0$, $C$ and $r_0$, which depend only on $d$, $C_M$, $\varepsilon$,
$\eta$ and $v$, such that the following holds if $\alpha\ge\alpha_0$. For every cell $u$ of scale
$1$ and every integer $r\ge r_0$, the probability that there are integers $k,z\ge1$ with
\eqref{eq:zG} and a multi-scale bad $(k,z,\lfloor8zG_k\rfloor)$-chain from $u$ is at most
$\exp\{-\alpha\,\Phi_d(r)\}$, where $\Phi_d$ is defined with this $C$.
\end{proposition}

\begin{proof}
Let $\alpha_1$ be the number of \cref{lem:Eholds}, put $\alpha_0=\max\{1,\alpha_1,\alpha_2\}$,
and assume that $\alpha\ge\alpha_0$. Then \eqref{eq:E} holds. Let $k,z\ge1$. Since
$\Delta_k\le N_k$, we have that $\lfloor8zG_k\rfloor\le24\,zM_kN_k/w_k$, so by
\cref{lem:chainprob} the probability that there is a multi-scale bad
$(k,z,\lfloor8zG_k\rfloor)$-chain from $u$ is at most $\exp\{-\frac c2z\psi_k\}$. For $k\ge1$ let
$z_k$ be the smallest integer $z\ge1$ with \eqref{eq:zG}. By \eqref{eq:E} we have that
$\frac c2\psi_k\ge\log2$, so a union bound over $z\ge z_k$ and over $k$ gives that the
probability in question is at most
\begin{equation}
\label{eq:sumk}
  \sum_{k\ge1}\sum_{z\ge z_k}\exp\Big\{-\frac c2\,z\,\psi_k\Big\}\ \le\
  2\sum_{k\ge1}\exp\Big\{-\frac c2\,z_k\psi_k\Big\} .
\end{equation}

We now bound $z_k\psi_k$ from below. Let $x_k=\ell_{k-1}/\ell$, so that $x_1=1/m$ and
$x_k=m^{k-2}((k-1)!)^a\ge1$ for $k\ge2$, and put $a'=ad+4a+2$ and $C_7=18\cdot3^d\,m^{2d+4}$. We
have that $\Delta_1=1$. For $k\ge2$, since $\ell_k/\ell=mk^ax_k$ and
$\beta_k/\beta=m^2x_k^2k^{8/\Theta}$ with $8/\Theta\le2a$, we have that
$\Delta_k\le m^2k^{2a}x_k^2$. Together with \eqref{eq:Mkbound} and $1/w_k\le2k^2$ this gives
that
\[
  G_1\ \le\ C_7\,2^{a'}\qquad\text{and}\qquad G_k\ \le\ C_7\,(k+1)^{a'}\,x_k^2\quad
  \text{for }k\ge2 .
\]
Recall also that $\psi_1=\alpha$ and that $\psi_k\ge\alpha x_k^d/(k+1)^4$ for $k\ge2$; see the
proof of \eqref{eq:psilower}. Since $z_k\ge\max\{1,r/(8(d+1)G_k)\}$, we obtain with
$c_8=c/(16(d+1)C_7)$ that
\begin{equation}
\label{eq:zpsi}
  \frac c2\,z_k\psi_k\ \ge\ c_8\,\alpha\,\chi_k(r)\qquad\text{for every }k\ge1 ,
\end{equation}
where
\[
  \chi_1(r)=\frac r{2^{a'}}\qquad\text{and}\qquad
  \chi_k(r)=\frac{\max\{x_k^d,\ r\,x_k^{d-2}\}}{(k+1)^{a'+4}}\quad\text{for }k\ge2 .
\]
Since $x_k\ge((k-1)!)^a$, there is $k_0\ge2$, which depends only on $a$, $d$ and $c_8$, such
that
\begin{equation}
\label{eq:kzero}
  c_8\,\frac{x_k}{(k+1)^{a'+4}}\ \ge\ e^k\qquad\text{for every }k\ge k_0 .
\end{equation}
We will also use that $\sum_{k\ge K}\exp\{-se^k\}\le2\exp\{-se^K\}$ for all $s\ge1$ and
$K\ge1$, which holds since each term of the sum is at most half of the previous one.

Let first $d\le2$. Then $\max\{x_k^d,rx_k^{d-2}\}\ge r^{d/2}$ for every $k\ge2$, as one sees by
distinguishing whether $x_k^2\ge r$ or not. Let $K=\lceil\log r\rceil$, and let $r$ be so large
that $K\ge k_0$. For $2\le k<K$ we have that $\chi_k(r)\ge r^{d/2}/K^{a'+4}$. For $k\ge K$ we
have that $c_8\chi_k(r)\ge c_8x_k/(k+1)^{a'+4}\ge e^k$ by \eqref{eq:kzero}, where we used that
$x_k^d\ge x_k$, and $e^K\ge r$. By \eqref{eq:sumk} and \eqref{eq:zpsi}, the probability in
question is therefore at most
\[
  2\exp\Big\{-\frac{c_8\,\alpha\,r}{2^{a'}}\Big\}
  +2K\exp\Big\{-\frac{c_8\,\alpha\,r^{d/2}}{K^{a'+4}}\Big\}+4\exp\{-\alpha\,r\} .
\]
Since $\alpha\ge1$ and $K\le2\log r$, this is at most
$\exp\{-\alpha\,r^{d/2}/(\log r)^{a'+5}\}$ if $r$ is large enough, where it suffices that $r$ is
larger than a number that depends only on $a'$ and $c_8$.

Let now $d\ge3$. For $2\le k<k_0$ we have that $\chi_k(r)\ge r/k_0^{a'+4}$, since $x_k\ge1$. For
$k\ge k_0$ we have that $c_8\chi_k(r)\ge c_8\,r\,x_k/(k+1)^{a'+4}\ge re^k$ by \eqref{eq:kzero},
where we used that $x_k^{d-2}\ge x_k$. So the probability in question is at most
\[
  2\exp\Big\{-\frac{c_8\,\alpha\,r}{2^{a'}}\Big\}
  +2k_0\exp\Big\{-\frac{c_8\,\alpha\,r}{k_0^{a'+4}}\Big\}+4\exp\{-\alpha\,r\} ,
\]
which is at most $\exp\{-\alpha\,r/C\}$ with $C=2\max\{2^{a'},k_0^{a'+4}\}/c_8$, if $r$ is
larger than a number that depends only on $a'$, $k_0$ and $c_8$.

This proves the proposition, with $C=a'+5$ for $d\le2$. The numbers $m$, $a$, $\Theta$, $c$ and
$\alpha_2$ depend only on $d$, $C_M$, $\varepsilon$, $\eta$ and $v$, and so do $\alpha_0$, $C$
and $r_0$.
\end{proof}

\section{Proof of \texorpdfstring{\cref{thm:main}}{Theorem 1.1}}
\label{sec:proofmain}

We start with a property of d-paths, which we will need for the cells of height $0$. Recall that
a cell $(b,0)$ is reachable from a closed $u\in\LL$ if some d-path from $u$ visits a cell with
base $b$. The next lemma shows that there is then also a d-path from $u$ to the cell $(b,0)$
itself.

\begin{lemma}
\label{lem:zero}
Let $u\in\LL$ be closed, and suppose that there is a d-path from $u$ to a cell $(b,h)$. Then
there is a d-path from $u$ to the cell $(b,0)$.
\end{lemma}

\begin{proof}
We show that if $h\ne0$, then there is a d-path from $u$ to a cell $(b,h')$ with $|h'|=|h|-1$.
The lemma then follows by induction on $|h|$. Let $(b_0,h_0),\dots,(b_n,h_n)$ be a d-path from
$u$ to $(b,h)$, where $h\ne0$. Since $h_0=0$, the path has a vertical move. Let the move from
$(b_{j-1},h_{j-1})$ to $(b_j,h_j)$ be its last vertical move, so that $b_j=b_{j-1}$ and
$|h_j|=|h_{j-1}|+1$, and the remaining $r=n-j$ moves are diagonal. Each of them decreases the
absolute value of the height by one, so $|h|=|h_{j-1}|+1-r$. Since $|h|\ge1$, we have that
$r\le|h_{j-1}|$. If $r=0$, then $b_{j-1}=b$ and $|h_{j-1}|=|h|-1$, so the path up to the cell
$(b_{j-1},h_{j-1})$ is a d-path as required.

Let now $r\ge1$, so that $h_{j-1}\ne0$, and let $\sigma\in\{-1,1\}$ be the sign of $h_{j-1}$.
Consider the sequence
\[
  (b_0,h_0),\ \dots,\ (b_{j-1},h_{j-1}),\ (b_{j+1},h_{j-1}-\sigma),\ (b_{j+2},h_{j-1}-2\sigma),\
  \dots,\ (b_n,h_{j-1}-r\sigma) .
\]
Its first $j-1$ moves are moves of the d-path. Each of the remaining $r$ moves changes the base
by a unit vector, since $b_j=b_{j-1}$, and changes the height by one unit towards $0$. Moreover,
it starts from a cell whose height has absolute value at least $|h_{j-1}|-(r-1)\ge1$, so it is a
diagonal move. The last cell of the sequence is $(b,h')$ with $h'=h_{j-1}-r\sigma$, and
$|h'|=|h_{j-1}|-r=|h|-1$. The cells of the sequence need not be distinct. If a cell appears more
than once, we remove the part of the sequence after its first appearance up to and including its
last appearance, and we repeat this until all cells are distinct. Every move of the resulting
sequence is a move of the sequence above, and its first and its last cell are still $u$ and
$(b,h')$. So it is a d-path from $u$ to $(b,h')$.
\end{proof}

We now turn to the proof of the theorem. Let $\alpha_0$, $C$ and $r_0$ be the numbers of
\cref{prop:chains}, and assume \eqref{eq:alpha}. These numbers depend only on $d$, $C_M$,
$\varepsilon$, $\eta$ and $v$. We work on the event of probability one on which the conclusion of
\cref{lem:assigned} holds.

Let $u\in\LL$, let $r\ge1$ be an integer, and consider a d-path $\zeta_0,\dots,\zeta_n$ from
$u=\zeta_0$ to a cell $\zeta_n$ with $\|\zeta_n-u\|_1\ge r$. Let $h_i$ be the height of
$\zeta_i$ and put $g_i=|h_i|$. We regard every diagonal move of the path as a descending step,
and every vertical move as a marked step whose mark is the cell that the move enters and whose
sign is $+$. We claim that this gives a marked walk in the sense of \cref{def:walk}. Indeed,
$n\ge1$ and $g_0=0\le g_n$. A diagonal move changes the base by a unit vector and the height by
one unit towards $0$, so $\|\zeta_i-\zeta_{i-1}\|_\infty=1$ and $g_i=g_{i-1}-1$ for such a move.
A vertical move enters a bad cell, so its mark $\zeta_i$ is bad, and we have that
$\|\zeta_i-\zeta_{i-1}\|_\infty=1$ and $g_i=g_{i-1}+1$. The first move of the path is vertical,
since a diagonal move is not allowed from a cell of height $0$, so there is a marked step. There
are no bridges. It remains to check \eqref{eq:jump}. Let $i\le i'$ be vertical moves whose marks
$\zeta_i$ and $\zeta_{i'}$ have the same assigned ancestor, and let $k$ be its scale. Then
$a_k(\zeta_i)=a_k(\zeta_{i'})$, so $\|\zeta_{i'}-\zeta_i\|_\infty\le\Delta_k-1$ by
\eqref{eq:diam}, and in particular $g_{i'}-g_i\le\Delta_k-1$. Together with
$\|\zeta_i-\zeta_{i-1}\|_\infty=1$ and $g_i-g_{i-1}=1$ this gives \eqref{eq:jump}.

By \cref{lem:walkchain} there are therefore integers $k,z\ge1$ with \eqref{eq:zG} and a
multi-scale bad $(k,z,\lfloor8zG_k\rfloor)$-chain from $u$. So by \cref{prop:chains}, for every
integer $r\ge r_0$ the probability that there is a d-path from $u$ to a cell $v$ with
$\|v-u\|_1\ge r$ is at most $\exp\{-\alpha\,\Phi_d(r)\}$. This is the first assertion of the
theorem. If $\rad_u(H_u)\ge r$, then there is a cell $v=(b,h)\in H_u$ with $\|v-u\|_1\ge r$. By
the definition of reachability there is a d-path from $u$ to a cell $v'=(b,h')$ with
$|h'|\ge|h|$, and then $\|v'-u\|_1\ge\|v-u\|_1\ge r$. This gives \eqref{eq:hillbound}.

It remains to prove the existence of the surface. The bound \eqref{eq:hillbound} gives
\eqref{eq:summable}. If the law of the family $(\Est(i,\tau))$ is invariant under the
translations of $\LL$, then the claim is \cite[Theorem 3.1]{GS19b}. In general we argue as in
the proof of that theorem. Let $u\in\LL$, and let $M_u$ be the union of all hills that contain
$u$, as in \cite[Definition 3.1]{GS19b}. If $\rad_u(M_u)\ge r$, then there is $v\in\LL$ such that
$u\in H_v$ and $\rad_u(H_v)\ge r$, and hence
$\rad_v(H_v)\ge\max\{\|v-u\|_1,\,r-\|v-u\|_1\}$. Write $\bar p(s)$ for the supremum over
$v\in\LL$ of $\Prob[\rad_v(H_v)\ge s]$. Distinguishing whether $\|v-u\|_1\le r/2$ or not, we
obtain that
\[
  \Prob\big[\rad_u(M_u)\ge r\big]\ \le\ C\,r^d\,\bar p(r/2)+C\sum_{s\ge r/2}s^{d-1}\,\bar p(s)
\]
for a constant $C$ that depends only on $d$, and the right-hand side tends to $0$ as
$r\to\infty$ by \eqref{eq:summable}. So almost surely $\rad_u(M_u)<\infty$ for every $u\in\LL$,
and therefore $F_+$ and $F_-$ are finite. The proof of \cite[Theorem 3.1]{GS19b} shows that
whenever $F_+$ and $F_-$ are finite, they are Lipschitz and all cells of $F$ are good. In that
proof, a d-path which ends at the cell $(b,l)$ is extended by a vertical move, where $l\ge0$ is
the largest height of a cell with base $b$ in $M_{(b,0)}$. For $l\ge1$ such a d-path exists by
the definition of reachability and the choice of $l$, and for $l=0$ it exists by
\cref{lem:zero}. The same applies to $F_-$ with the smallest height. \qed

\section{Proof of \texorpdfstring{\cref{thm:surround}}{Theorem 1.6}}
\label{sec:proofsurround}

Throughout this section we assume the conditions of \cref{thm:main}, with $\alpha_0$, $C$ and
$r_0$ as in \cref{sec:proofmain}, and we work on the event of probability one on which the
conclusion of \cref{lem:assigned} holds. Let
\[
  \mathcal N\ =\ \big\{b\in\Z^d:\ F_+(b)\ne0\big\} .
\]
By \cite[Definitions 3.1 and 3.2]{GS19b} we have that $b\in\mathcal N$ if and only if the cell
$(b,0)$ belongs to the hill of some closed cell $u\in\LL$, that is, if and only if some d-path
from a closed cell $u\in\LL$ visits a cell with base $b$. By \cref{lem:zero} there is then a
d-path from $u$ to the cell $(b,0)$ itself.

\begin{proof}[Proof of \eqref{eq:nozero}]
Let $r\ge1$, and let $b_0,b_1,\dots,b_n$ be a $*$-path of bases with
$b_i\in\mathcal N$ for every $i$ and $\|b_n-b_0\|_1\ge r$. For every $i$ we choose a closed cell
$u_i\in\LL$ and a d-path $\gamma_i$ from $u_i$ to $(b_i,0)$. We construct from these a walk from
$(b_0,0)$ to $(b_n,0)$. For $i=0,1,\dots,n$ in turn, the walk follows $\gamma_i$ backwards from
$(b_i,0)$ to $u_i$, then makes one step from $u_i$ to $u_i$, which we call a \emph{root step},
and then follows $\gamma_i$ forwards from $u_i$ to $(b_i,0)$. If $i<n$, it then makes one step
from $(b_i,0)$ to $(b_{i+1},0)$. Let $\zeta_0,\dots,\zeta_N$ be the cells of the walk in their
order, with repetitions, and let $h_j$ be the height of $\zeta_j$. We put $g_j=-|h_j|$ if
$\zeta_j$ belongs to a part of the walk that follows some $\gamma_i$ backwards, and
$g_j=|h_j|$ if it belongs to a part that follows some $\gamma_i$ forwards. The parts begin and
end at cells of height $0$, so this defines $g_j$ for every $j$, and $g_0=g_N=0$.

We claim that this is a marked walk in the sense of \cref{def:walk}, if the steps are regarded
as follows.
\begin{enumerate}[(1)]
\item A step from $(b_i,0)$ to $(b_{i+1},0)$ is a bridge.
\item A step along a diagonal move of some $\gamma_i$, forwards or backwards, is a descending
  step.
\item A step that follows a vertical move of some $\gamma_i$ forwards is a marked step with sign
  $+$, and its mark is the cell $\zeta_j$ that the step enters.
\item A step that follows a vertical move of some $\gamma_i$ backwards is a marked step with
  sign $-$, and its mark is the cell $\zeta_{j-1}$ that the step leaves.
\item A root step at $u_i$ is a marked step with sign $+$ and mark $u_i$.
\end{enumerate}
For (1), the two cells are at $\ell^\infty$-distance $1$, and $g$ is $0$ before and after the
step. For (2), a diagonal move changes the base by a unit vector and decreases the absolute
value of the height by one. Followed forwards, it decreases $g=|h|$ by one. Followed backwards,
it increases the absolute value of the height by one, and so it decreases $g=-|h|$ by one. In
(3) and (4) the mark is the cell that the vertical move of $\gamma_i$ enters, which is bad, and
in (5) the mark is bad since $u_i$ is closed. The root step at $u_0$ is a marked step, and
between two bridges there is a root step.

It remains to check \eqref{eq:jump}. Let $j\le j'$ be marked steps with the same key, let $x$
and $x'$ be their marks, and let $k$ be the scale of their common assigned ancestor. Then
$a_k(x)=a_k(x')$, so by \eqref{eq:diam} we have that $\|x'-x\|_\infty\le\Delta_k-1$, and the
absolute values of the heights of $x$ and $x'$ differ by at most $\Delta_k-1$. Write $|x|_h$ for
the absolute value of the height of a cell $x$. Suppose first that the sign is $+$. Then
$x=\zeta_j$ and $x'=\zeta_{j'}$, and we have that $\|x-\zeta_{j-1}\|_\infty\le1$,
$g_{j-1}\ge|x|_h-1$ and $g_{j'}=|x'|_h$. Hence
\[
  \|x-\zeta_{j-1}\|_\infty+\|\zeta_{j'}-x\|_\infty\ \le\ 1+(\Delta_k-1)\qquad\text{and}\qquad
  g_{j'}-g_{j-1}\ \le\ |x'|_h-|x|_h+1\ \le\ \Delta_k .
\]
Suppose now that the sign is $-$. Then $x=\zeta_{j-1}$ and $x'=\zeta_{j'-1}$, and we have that
$\|\zeta_{j'}-x'\|_\infty=1$, $g_{j-1}=-|x|_h$ and $g_{j'}=-|x'|_h+1$. Hence
\[
  \|x-\zeta_{j-1}\|_\infty+\|\zeta_{j'}-x\|_\infty\ \le\ 0+1+(\Delta_k-1)\qquad\text{and}\qquad
  g_{j'}-g_{j-1}\ =\ |x|_h-|x'|_h+1\ \le\ \Delta_k .
\]
This proves the claim. Note that the sign in the key is needed here. For a step with sign $+$
the mark is at distance at most $1$ from the cell before the step, and for a step with sign $-$
it is at distance $1$ from the cell after the step.

The walk starts at $(b_0,0)$ and ends at $(b_n,0)$, and $\|b_n-b_0\|_1\ge r$. So by
\cref{lem:walkchain} there are integers $k,z\ge1$ with \eqref{eq:zG} and a multi-scale bad
$(k,z,\lfloor8zG_k\rfloor)$-chain from $(b_0,0)$. By \cref{prop:chains} this has probability at
most $\exp\{-\alpha\,\Phi_d(r)\}$ for every integer $r\ge r_0$, uniformly in $b_0$. Since on
the event $\mathcal C_r(b)$ there is a path as above with $b_0=b$, this is \eqref{eq:nozero}.
\end{proof}

For the surrounding we will need the following lemma, in which only nearest-neighbour paths
occur.

\begin{lemma}
\label{lem:surround}
Almost surely the following holds for every integer $r\ge1$. The surface $F$ does not surround
the origin at distance $r$ if and only if there is a nearest-neighbour path
$0=b_0,b_1,\dots,b_n$ in $\Z^d$ such that $\|b_n\|_1\ge r+1$ and $b_i\in\mathcal N$ for every
$i$.
\end{lemma}

\begin{proof}
By \cref{thm:main} the functions $F_+$ and $F_-$ are almost surely finite and Lipschitz, that
is, their values at two bases at $\ell^1$-distance $1$ differ by at most $1$. We work on this
event. Recall that $F_+(b)=0$ if and only if $F_-(b)=0$, by \cite[Definition 3.2]{GS19b}. So
for $b\in\mathcal N$ the cell $(b,0)$ does not belong to $F$.

Suppose first that there is a path $b_0,\dots,b_n$ as in the lemma. Then
$(b_0,0),\dots,(b_n,0)$ is a nearest-neighbour path of cells. It starts at the origin, it does
not intersect $F$, and it ends at $\ell^1$-distance at least $r+1$ from the origin. So $F$ does
not surround the origin at distance $r$.

Suppose now that there is no such path, and consider a nearest-neighbour path of cells that
starts at the origin and does not intersect $F$. We show by induction along the path that every
cell $(b,h)$ of the path satisfies $F_-(b)<h<F_+(b)$, and that $b$ is joined to the base $0$ by
a nearest-neighbour path in $\mathcal N$. For the origin this holds, since it does not belong to
$F$, so that $F_+(0)\ne0$ and $F_-(0)\ne0$. Let now $(b,h)$ be a cell of the path with these
properties. If the next step changes the height to $h'$, then $F_-(b)\le h'\le F_+(b)$, and both
inequalities are strict since the cell $(b,h')$ does not belong to $F$. If the next step changes
the base to $b'$ with $\|b'-b\|_1=1$, then the Lipschitz property gives that
$F_+(b')\ge F_+(b)-1\ge h$ and $F_-(b')\le F_-(b)+1\le h$, and again both inequalities are
strict since the cell $(b',h)$ does not belong to $F$. In particular $F_+(b')\ne F_-(b')$, so
$b'\in\mathcal N$, and $b'$ is joined to the base $0$ by a nearest-neighbour path in
$\mathcal N$.

Let $(b,h)$ be a cell of the path. By what we have shown and by the assumption,
$\|b\|_1\le r$. Put $s=r+1-\|b\|_1$, and let $e\in\Z^d$ be a unit vector such that
$\|b+je\|_1=\|b\|_1+j$ for every $j\ge0$. The bases $b,b+e,\dots,b+se$ form a nearest-neighbour
path from $b$ to a base at $\ell^1$-distance $r+1$ from $0$. By the assumption they do not all
belong to $\mathcal N$, so there is $j\in\{1,\dots,s\}$ with $F_+(b+je)=F_-(b+je)=0$. By the
Lipschitz property, $F_+(b)\le j\le s$ and $F_-(b)\ge-s$. Hence $|h|<s$, and so
$\|b\|_1+|h|\le r$. So the path stays within $\ell^1$-distance $r$ of the origin, and $F$
surrounds the origin at distance $r$.
\end{proof}

\begin{proof}[Proof of the remaining assertions]
Let $r\ge1$ be an integer. A nearest-neighbour path is a $*$-path. So by \cref{lem:surround},
almost surely, if $F$ does not surround the origin at distance $r$ then the event
$\mathcal C_{r+1}(0)$ occurs, and with it the event $\mathcal C_r(0)$. Therefore the probability
that $F$ does not surround the origin at distance $r$ is at most $\Prob[\mathcal C_r(0)]$, and
the bound follows from \eqref{eq:nozero}.

Finally, if the $*$-connected component of $b$ in $\mathcal N$ is infinite, then
$\mathcal C_r(b)$ occurs for every $r$, and by \eqref{eq:nozero} this has probability $0$. So
almost surely all $*$-connected components of $\mathcal N$ are finite. For $d=1$ this means that
$F_+$ has a zero to the right and a zero to the left of every $b\in\Z$. Hence $F_+$ vanishes at
infinitely many $b>0$ and at infinitely many $b<0$, and $F_-$ vanishes at the same points.
\end{proof}

\section{An example}
\label{sec:example}

In this section we show that the conclusion of \cref{thm:main} can fail if the assumption
\eqref{eq:conf} is replaced by the assumption \eqref{eq:wbound} of \cite[Theorem 2.1]{GS19b}.

Let $d=1$ and $\mu_{x,x+1}=1$ for all $x$, so that $C_M=1$ and $\mu_x=2$, the random walk is the
continuous-time simple random walk with jump rate $1$, and the particles have density
$\rho:=2\lambda_0$ at every site. Let $\ell=2$, $\eta=1$ and $w=\frac12$. Fix
$\beta\in(0,\frac12]$, put $\varepsilon=\beta^2$ and $p=e^{-\beta}$, and fix $q$ with
$p<q<1-\varepsilon$; this is possible since $e^{-\beta}\le1-\beta+\beta^2/2<1-\beta^2$. For a
cell $(i,\tau)$ let $Y(i,\tau)$ be the number of particles that are at the site $2i+1$ at time
$\tau\beta$ and do not jump during $[\tau\beta,(\tau+1)\beta]$, and let
\[
  \Est(i,\tau)\ =\ \big\{Y(i,\tau)\ge q\rho\big\} .
\]
These events are increasing, they are restricted to the super-cells, and they are invariant
under translations. Here an event is increasing if it is preserved when particles are added with
their whole trajectories, as in \cref{sec:setting}. Note that $Y(i,\tau)$ is not a function of
the numbers of particles at the sites. Indeed, suppose that a particle arrives at the site
$2i+1$ during $[\tau\beta,(\tau+1)\beta]$ and that later in this interval either this particle or
a particle that was at the site at time $\tau\beta$ jumps to a given neighbouring site. The
numbers of particles at all sites and all times are the same in the two cases, but the values of
$Y(i,\tau)$ differ by one. So the example does not concern events that are monotone in these
numbers, which is the order considered in \cite[Section 2.2]{BS23}.

\begin{proposition}
\label{prop:example}
In the setting just described the following holds.
\begin{enumerate}[(i)]
\item For any positive constants $c_0,c_1,c_2$, the conditions $\beta/\ell^2<c_0$ and
  \eqref{eq:wbound} hold if $\beta$ is small enough. The left-hand side of \eqref{eq:conf}
  equals $e^{-\beta}$, which is smaller than $1-\varepsilon/8$.
\item For fixed $\beta$ and $q$, the number $\alpha$ of \eqref{eq:alpha} tends to infinity as
  $\rho\to\infty$.
\item There is $\rho_0$, depending on $\beta$ and $q$, such that for every $\rho\ge\rho_0$ almost
  surely there is no function $f\colon\{0,1,2,\dots\}\to\Z$ with $|f(t+1)-f(t)|\le1$ for all $t$
  such that the cells $(f(t),t)$, $t\ge0$, are all good. In particular, almost surely there is
  no two-sided Lipschitz surface all of whose cells are good.
\end{enumerate}
\end{proposition}

\begin{proof}
(i) We have $\beta/\ell^2=\beta/4$, and the right-hand side of \eqref{eq:wbound} is
$(\beta\log(8c_1/\beta^2)/(4c_2))^{1/2}$, which tends to $0$ as $\beta\to0$. Since
$Q_{w\ell}=[-\frac12,\frac12]$, a random walk has displacement inside $Q_{w\ell}$ during
$[0,\eta\beta]$ if and only if it does not jump during $[0,\beta]$, which has probability
$e^{-\beta}<1-\beta^2/8$.

(ii) In the definition of $\nu_{i,\tau}$ the particles are conditioned not to jump, so
$Y(i,\tau)$ is then a Poisson random variable with mean $(1-\varepsilon)\rho$. Since
$q<1-\varepsilon$, the Chernoff bound gives that
$1-\nu_{i,\tau}\le\exp\{-(1-\varepsilon)\rho x^2/2\}$ with $x=1-q/(1-\varepsilon)$. Moreover,
$C_M^{-1}\varepsilon^2\lambda_0\ell=\varepsilon^2\rho$.

(iii) The trajectories $(X_s)_{s\ge0}$ of the particles form a Poisson point process on the
space of paths, and we denote its intensity measure by $\rho\cM$, so that $\cM$ does not depend
on $\rho$. For $h\in\Z$ and an integer $t\ge0$ let $B(h,t)$ be the set of paths that are at
$2h+1$ at time $t\beta$ and do not jump during $[t\beta,(t+1)\beta]$. Then $Y(h,t)$ is the number
of particles whose trajectory is in $B(h,t)$, and $\cM(B(h,t))=p$.

For $n\ge1$ let $T_n$ be the set of the $M=2^n$ integers $\sum_{j=0}^{n-1}a_j9^j$ with
$a_j\in\{0,1\}$. If $s<t$ are consecutive elements of $T_n$, then $t-s=9^j-\sum_{i<j}9^i\le9^j$
for some $j\le n-1$, and each $j$ occurs for $2^{n-j-1}$ pairs. A function $f$ as in (iii) with
a given value $f(0)$ satisfies $|f(t)-f(s)|\le t-s$, so the number of possible restrictions of
such functions to $T_n$ is at most
\begin{equation}
\label{eq:count27}
  \prod_{j=0}^{n-1}\big(2\cdot9^j+1\big)^{2^{n-j-1}}\ \le\ 27^M ,
\end{equation}
since $\sum_{j\ge0}2^{-j-1}\log(3\cdot9^j)=\log27$.

Fix now heights $(h_t)_{t\in T_n}$, write $B_t=B(h_t,t)$ and $S=\sum_{t\in T_n}Y(h_t,t)$. A path
in $B_s$ is at $2h_s+1$ at time $(s+1)\beta$. So, by the Markov property, for all
$t_1<\dots<t_r$ in $T_n$,
\[
  \cM\big(B_{t_1}\cap\dots\cap B_{t_r}\big)\ \le\ p\prod_{i=2}^{r}b(t_i-t_{i-1}),\qquad
  \text{where}\quad b(j):=\sup_{x\in\Z}\Prob_0\big[X_{(j-1)\beta}=x\big] .
\]
We have that $b(j)\le\min\{1,C_\beta j^{-1/2}\}$ for a constant $C_\beta$, by the local limit
theorem for the simple random walk. If $s<t$ are elements of $T_n$ and $j$ is the largest
index in which their digits differ, then $t-s\ge9^j-\sum_{i<j}9^i\ge\frac789^j$, and for given
$s$ and $j$ there are at most $2^j$ such $t$. Hence
\[
  \sum_{t\in T_n,\,t>s}b(t-s)\ \le\ \sum_{j\ge0}2^j\,C_\beta\Big(\frac78\,9^j\Big)^{-1/2}\ =:\ K\ <\ \infty
\]
for every $s\in T_n$ and every $n$. Let $\vartheta>0$ and $y=e^\vartheta-1$ with $Ky<1$. By the
formula for the Laplace functional of a Poisson point process,
\[
  \log\E\big[e^{\vartheta S}\big]\ =\ \rho\int\Big(\prod_{t\in T_n}\big(1+y\mathbf 1_{B_t}\big)-1\Big)\,d\cM
  \ \le\ \rho\sum_{r\ge1}y^r\,M\,p\,K^{r-1}\ =\ \rho M\,\frac{p\,y}{1-Ky} ,
\]
where we expanded the product and used the two previous displays. Since $q>p$, we can choose
$\vartheta$ so small that $a_*:=\vartheta q-py/(1-Ky)>0$. If the cells $(h_t,t)$, $t\in T_n$, are
all good, then $S\ge q\rho M$. By the exponential Chebyshev inequality this has probability at
most $\exp\{-a_*\rho M\}$. Together with \eqref{eq:count27} we obtain that the probability that
there is a function $f$ as in (iii) with a given value $f(0)$ is at most
$\exp\{-(a_*\rho-\log27)\,2^n\}$ for every $n$. For $\rho\ge\rho_0:=1+(\log27)/a_*$ this tends to $0$
as $n\to\infty$, and a union bound over the values of $f(0)$ gives the first assertion. For the
second assertion, note that for $d=1$ the function $F_+$ of a two-sided Lipschitz surface of good
cells, restricted to $\{0,1,2,\dots\}$, would be a function $f$ of this kind.
\end{proof}

By \cref{prop:example}, for $\beta$ small and $\rho$ large the assumptions of the statement of
\cite[Theorem 2.1]{GS19b} other than $d\ge2$ hold in dimension one, with any number $\alpha_0$
that does not depend on $\lambda_0$ and on the events, and there is no Lipschitz surface.

The same events give an example for every $d\ge2$, which is the range of
\cite[Theorem 2.1]{GS19b}, and there the absence of a surface has a shorter proof. Let $d\ge2$
and $\mu_{x,y}=1$ for all edges, so that $\mu_x=2d$ and the particles have density
$\rho:=2d\lambda_0$ at every site. Let $\ell$, $\eta$, $w$, $\beta$, $\varepsilon$, $p$ and $q$
be as above, let $Y(i,\tau)$ be the number of particles that are at the site $2i+(1,\dots,1)$ at
time $\tau\beta$ and do not jump during $[\tau\beta,(\tau+1)\beta]$, and let
$\Est(i,\tau)=\{Y(i,\tau)\ge q\rho\}$. Parts (i) and (ii) of \cref{prop:example} hold with the
same proofs, where now $C_M^{-1}\varepsilon^2\lambda_0\ell^d=2^{d-1}\varepsilon^2\rho/d$. For the
absence of a surface we consider only the cells with time index $0$. The variables $Y(i,0)$,
$i\in\Z^d$, concern the particles at distinct sites at time $0$, so they are independent Poisson
random variables with mean $p\rho$, and each of these cells is good with probability
$g(\rho):=\Prob[Y(0,0)\ge q\rho]$. Since $q>p$, the Chernoff bound gives that $g(\rho)\to0$ as
$\rho\to\infty$. Let the height of a cell be its first spatial coordinate, and for an integer
$t\ge0$ let $b_t\in\Z^d$ be the base whose first coordinate is $t$ and whose other coordinates,
including the time coordinate, are $0$. If there is a two-sided Lipschitz surface of good cells,
then $f(t)=F_+(b_t)$ satisfies $|f(t+1)-f(t)|\le1$ for all $t\ge0$, and the cells with base
$b_t$ and height $f(t)$ are good. For a given value of $f(0)$ and every $n\ge1$ there are $3^n$
possibilities for $f(1),\dots,f(n)$, and each of them requires that $n+1$ distinct cells with
time index $0$ are good. So the probability that there is such a function $f$ with a given value
of $f(0)$ is at most $3^ng(\rho)^{n+1}$ for every $n$, and this tends to $0$ as $n\to\infty$ if
$g(\rho)<1/3$. A union bound over the values of $f(0)$ shows that for $\rho$ large enough there is
almost surely no two-sided Lipschitz surface of good cells.

\section{Lower bounds}
\label{sec:lower}

In this section we show that the powers of $r$ in the bounds of \cref{thm:main,thm:surround}
cannot be improved. Let $d\ge1$ and $\mu_{x,y}=1$ for all edges, so that $C_M=1$ and
$\mu_x=2d$, the random walk is the continuous-time simple random walk on $\Z^d$ with jump rate
$1$, and the particles have density $\rho:=2d\lambda_0$ at every site. Let $\ell=\eta=1$, fix
$\beta>0$ and $\varepsilon\in(0,1)$, and let $w$ be so large that \eqref{eq:conf} holds. For a
cell $(i,\tau)$ let
\[
  \Est(i,\tau)\ =\ \big\{\text{there is a particle at the site $i$ at time $\tau\beta$}\big\} .
\]
These events are increasing, they are restricted to the super-cells, and they are invariant
under translations. In the definition of $\nu_{i,\tau}$ the number of particles at the site $i$
at time $\tau\beta$ is a Poisson random variable with mean $(1-\varepsilon)\rho$, so
$1-\nu_{i,\tau}=\exp\{-(1-\varepsilon)\rho\}$, and the number $\alpha$ of \eqref{eq:alpha} is
\begin{equation}
\label{eq:alphalower}
  \alpha\ =\ \rho\,\min\Big\{\frac{\varepsilon^2}{2d},\ 1-\varepsilon\Big\} .
\end{equation}
So for fixed $\beta$ and $\varepsilon$ the assumption \eqref{eq:alpha} holds if $\rho$ is large
enough, and \cref{thm:main,thm:surround} apply. Let the height of a cell be its first spatial
coordinate, and let $e_1\in\Z^d$ be the first unit vector. For $j\in\Z$ let $b_j\in\Z^d$ be the
base whose time coordinate is $j$ and whose other coordinates are $0$. So the cells with base
$b_j$ and heights $0$ and $1$ are the cells $(0,j)$ and $(e_1,j)$ of the tessellation, and the
cell with base $b_0$ and height $0$ is the origin.

\begin{proposition}
\label{prop:lower}
In the setting just described, let $n\ge1$ and let $\mathcal V_n$ be the event that at each of
the times $j\beta$, $0\le j\le n$, there is no particle at the sites $0$ and $e_1$. Let
$\mathcal R_n=\{X_{j\beta}:0\le j\le n\}$ be the set of the sites at which the random walk is at
these times.
\begin{enumerate}[(i)]
\item On $\mathcal V_n$ there is a d-path from the origin to the cell with base $b_n$ and height
  $1$, which is at $\ell^1$-distance $n+1$ from the origin, and $F_+(b_j)\ne0$ for
  $0\le j\le n$.
\item We have that $\Prob[\mathcal V_n]\ge\exp\{-2\rho\,\E_0|\mathcal R_n|\}$.
\item There is a constant $C_9$, which depends only on $d$ and $\beta$, such that
  $\E_0|\mathcal R_n|\le C_9\sqrt n$ for $d=1$ and $\E_0|\mathcal R_n|\le C_9\,n/\log(n+1)$ for
  $d=2$. For every $d$ we have that $|\mathcal R_n|\le n+1$.
\end{enumerate}
\end{proposition}

\begin{proof}
(i) On $\mathcal V_n$ the cells with base $b_j$ and heights $0$ and $1$ are bad, that is,
closed, for $0\le j\le n$. Consider the sequence of cells
\[
  (b_0,0),\ (b_0,1),\ (b_1,0),\ (b_1,1),\ \dots,\ (b_n,0),\ (b_n,1) .
\]
Its cells are distinct and it starts at a closed cell of $\LL$. A move from $(b_j,0)$ to
$(b_j,1)$ keeps the base, changes the height from $0$ to $1$ and enters a closed cell, so it is a
vertical move. A move from $(b_j,1)$ to $(b_{j+1},0)$ changes the base by a unit vector and the
height by one unit towards $0$, and it starts from a cell of height $1$, so it is a diagonal
move. Hence the sequence is a d-path, and its last cell is at $\ell^1$-distance $n+1$ from the
origin. Moreover, each cell $(b_j,0)$ with $0\le j\le n$ is closed and so belongs to its own
hill, which gives that $F_+(b_j)\ne0$ by \cite[Definitions 3.1 and 3.2]{GS19b}.

(ii) The trajectories of the particles after time $0$ form a Poisson point process, in which the
starting points have intensity $\rho$ at every site and the particles move as independent random
walks. So the number of the particles that are at $0$ or at $e_1$ at one of the times $j\beta$,
$0\le j\le n$, is a Poisson random variable, and its mean is at most
\[
  \rho\sum_{y\in\{0,e_1\}}\ \sum_{x\in\Z^d}\Prob_x\big[X_{j\beta}=y\text{ for some }0\le j\le n\big]
  \ =\ 2\rho\,\E_0|\mathcal R_n| .
\]
Here we used that, by the invariance under translations, the probability in the sum equals
$\Prob_0[y-x\in\mathcal R_n]$, and that the sum of these probabilities over $x$ is
$\E_0|\mathcal R_n|$. The event $\mathcal V_n$ is the event that this number of particles is $0$, which gives
the claim.

(iii) Put $\Gamma_n=\sum_{j=0}^{n}\Prob_0[X_{j\beta}=0]$. For a site $y$ let $\sigma_y$ be the
smallest $j\ge0$ with $X_{j\beta}=y$. By the strong Markov property at the time $\sigma_y\beta$ and the
invariance under translations, on the event $\{\sigma_y\le n\}$ the conditional expectation of
the number of indices $j\in\{\sigma_y,\dots,\sigma_y+n\}$ with $X_{j\beta}=y$ is $\Gamma_n$. For
$\sigma_y\le n$ these indices are at most $2n$, and every index $j\le2n$ is counted for one site
$y$ only. Summing over $y$ we obtain that
\[
  \Gamma_n\,\E_0|\mathcal R_n|\ =\ \Gamma_n\sum_{y\in\Z^d}\Prob_0[\sigma_y\le n]\ \le\ 2n+1 .
\]
For the simple random walk we have that $\Prob_0[X_t=0]\ge c'(1+t)^{-d/2}$ for all $t\ge0$, with
a constant $c'>0$ that depends only on $d$. This follows from the local limit theorem for large
$t$, and from $\Prob_0[X_t=0]\ge e^{-t}$ for the remaining $t$. Since
$1+j\beta\le(1+\beta)(1+j)$, we obtain that
\[
  \Gamma_n\ \ge\ \frac{c'}{(1+\beta)^{d/2}}\sum_{j=0}^{n}(1+j)^{-d/2} ,
\]
and the sum on the right-hand side is at least $\sqrt{n+1}$ for $d=1$ and at least $\log(n+2)$
for $d=2$. This gives the two bounds on $\E_0|\mathcal R_n|$. The last assertion holds since
$\mathcal R_n$ consists of the positions at $n+1$ times.
\end{proof}

We now compare this with the upper bounds. Let $\rho$ be so large that \eqref{eq:alpha} holds,
and apply \cref{prop:lower} with $n=r+1$. By part (i), on $\mathcal V_{r+1}$ the hill of the
origin has radius at least $r+2$, and $b_0,b_1,\dots,b_{r+1}$ is a nearest-neighbour path of
bases $b$ with $F_+(b)\ne0$. So the event $\mathcal C_r(b_0)$ of \cref{thm:surround} occurs,
and by \cref{lem:surround} almost surely $F$ does not surround the origin at distance $r$.
Hence, by parts (ii) and (iii) and by \eqref{eq:alphalower}, the probabilities in
\eqref{eq:hillbound} and in \eqref{eq:nozero} and the probability that $F$ does not surround the
origin at distance $r$ are, for every integer $r\ge1$, at least
\[
  \exp\{-C'\alpha\sqrt r\}\ \text{ for }d=1,\qquad
  \exp\Big\{-\frac{C'\alpha\,r}{\log(r+1)}\Big\}\ \text{ for }d=2,\qquad
  \exp\{-C'\alpha\,r\}\ \text{ for }d\ge3 ,
\]
where $C'$ depends only on $d$, $\beta$ and $\varepsilon$. On the other hand, by
\cref{thm:main,thm:surround} they are at most $\exp\{-\alpha\,\Phi_d(r)\}$ for $r\ge r_0$. So
the power of $r$ in $\Phi_d$ cannot be increased for any $d$, and in this example the exponent
is proportional to $\alpha$, as in the upper bounds. For $d=2$ the example shows in addition
that the bounds do not hold with $\Phi_2(r)$ replaced by $r/(\log r)^q$ for any $q<1$.

\section*{Statement on AI use}
The AI systems Claude (Anthropic) and ChatGPT (OpenAI) were used in the preparation of this
paper. The gap in dimension one was found in the course of writing another
manuscript, and the counting argument of \cref{sec:count} was written in response to that. Claude helped to refine the counting argument and the overall structure of the paper. ChatGPT was used to find the examples of \cref{sec:example,sec:lower} and the counterexample in the introduction, and it suggested the form of the counting argument that gives the exponents of \cref{thm:main}. These were written out and checked with the assistance of Claude. The author has checked all statements and proofs and takes full responsibility for the content of this paper.


\begin{thebibliography}{99}

\bibitem{BHO26} R.\ Baldasso, M.\ R.\ Hil\'ario, I.\ Ornelas.
\emph{Epidemic phase transitions in the zero-range process.}
Preprint (2026).
\href{https://arxiv.org/abs/2607.22908}{arXiv:2607.22908}.

\bibitem{BS22} R.\ Baldasso, A.\ Stauffer.
\emph{Local survival of spread of infection among biased random walks.}
Electron.\ J.\ Probab.\ \textbf{27} (2022), 1--28.
\href{https://doi.org/10.1214/22-EJP861}{doi:10.1214/22-EJP861}.

\bibitem{BS23} R.\ Baldasso, A.\ Stauffer.
\emph{Local and global survival for infections with recovery.}
Stochastic Process.\ Appl.\ \textbf{160} (2023), 161--173.
\href{https://doi.org/10.1016/j.spa.2023.03.008}{doi:10.1016/j.spa.2023.03.008}.

\bibitem{BT20} R.\ Baldasso, A.\ Teixeira.
\emph{Spread of an infection on the zero range process.}
Ann.\ Inst.\ Henri Poincar\'e Probab.\ Stat.\ \textbf{56} (2020), 1898--1928.
\href{https://doi.org/10.1214/19-AIHP1021}{doi:10.1214/19-AIHP1021}.

\bibitem{DS23} D.\ Dauvergne, A.\ Sly.
\emph{Spread of infections in a heterogeneous moving population.}
Probab.\ Theory Related Fields \textbf{187} (2023), 73--131.
\href{https://doi.org/10.1007/s00440-023-01216-6}{doi:10.1007/s00440-023-01216-6}.

\bibitem{D99} T.\ Delmotte.
\emph{Parabolic Harnack inequality and estimates of Markov chains on graphs.}
Rev.\ Mat.\ Iberoam.\ \textbf{15} (1999), 181--232.
\href{https://doi.org/10.4171/RMI/254}{doi:10.4171/RMI/254}.

\bibitem{DDGHS10} N.\ Dirr, P.\ W.\ Dondl, G.\ R.\ Grimmett, A.\ E.\ Holroyd, M.\ Scheutzow.
\emph{Lipschitz percolation.}
Electron.\ Commun.\ Probab.\ \textbf{15} (2010), 14--21.
\href{https://doi.org/10.1214/ECP.v15-1521}{doi:10.1214/ECP.v15-1521}.

\bibitem{DGG26} A.\ Drewitz, G.\ Gallo, P.\ Gracar.
\emph{Lipschitz cutset for fractal graphs and applications to the spread of infections.}
Ann.\ Inst.\ Henri Poincar\'e Probab.\ Stat.\ \textbf{62} (2026), 830--878.
\href{https://doi.org/10.1214/24-AIHP1539}{doi:10.1214/24-AIHP1539}.

\bibitem{FS24} T.\ Finn, A.\ Stauffer.
\emph{Non-equilibrium multi-scale analysis and coexistence in competing first passage percolation.}
J.\ Eur.\ Math.\ Soc.\ \textbf{26} (2024), 1313--1363.
\href{https://doi.org/10.4171/JEMS/1309}{doi:10.4171/JEMS/1309}.

\bibitem{GS18} P.\ Gracar, A.\ Stauffer.
\emph{Percolation of Lipschitz surface and tight bounds on the spread of information among mobile agents.}
In: Approximation, Randomization, and Combinatorial Optimization. Algorithms and Techniques (APPROX/RANDOM 2018), LIPIcs \textbf{116} (2018), 39:1--39:17.
\href{https://doi.org/10.4230/LIPIcs.APPROX-RANDOM.2018.39}{doi:10.4230/LIPIcs.APPROX-RANDOM.2018.39}.

\bibitem{GS19a} P.\ Gracar, A.\ Stauffer.
\emph{Random walks in random conductances: decoupling and spread of infection.}
Stochastic Process.\ Appl.\ \textbf{129} (2019), 3547--3569.
\href{https://doi.org/10.1016/j.spa.2018.09.016}{doi:10.1016/j.spa.2018.09.016}.

\bibitem{GS19b} P.\ Gracar, A.\ Stauffer.
\emph{Multi-scale Lipschitz percolation of increasing events for Poisson random walks.}
Ann.\ Appl.\ Probab.\ \textbf{29} (2019), 376--433.
\href{https://doi.org/10.1214/18-AAP1420}{doi:10.1214/18-AAP1420}.

\bibitem{GH12} G.\ R.\ Grimmett, A.\ E.\ Holroyd.
\emph{Geometry of Lipschitz percolation.}
Ann.\ Inst.\ Henri Poincar\'e Probab.\ Stat.\ \textbf{48} (2012), 309--326.
\href{https://doi.org/10.1214/10-AIHP403}{doi:10.1214/10-AIHP403}.

\bibitem{HdHSdST15} M.\ Hil\'ario, F.\ den Hollander, V.\ Sidoravicius, R.\ S.\ dos Santos, A.\ Teixeira.
\emph{Random walk on random walks.}
Electron.\ J.\ Probab.\ \textbf{20} (2015), 1--35.
\href{https://doi.org/10.1214/EJP.v20-4437}{doi:10.1214/EJP.v20-4437}.

\bibitem{KS05} H.\ Kesten, V.\ Sidoravicius.
\emph{The spread of a rumor or infection in a moving population.}
Ann.\ Probab.\ \textbf{33} (2005), 2402--2462.
\href{https://doi.org/10.1214/009117905000000413}{doi:10.1214/009117905000000413}.

\bibitem{KS06} H.\ Kesten, V.\ Sidoravicius.
\emph{A phase transition in a model for the spread of an infection.}
Illinois J.\ Math.\ \textbf{50} (2006), 547--634.
\href{https://doi.org/10.1215/ijm/1258059486}{doi:10.1215/ijm/1258059486}.

\bibitem{KS08} H.\ Kesten, V.\ Sidoravicius.
\emph{A shape theorem for the spread of an infection.}
Ann.\ of Math.\ (2) \textbf{167} (2008), 701--766.
\href{https://doi.org/10.4007/annals.2008.167.701}{doi:10.4007/annals.2008.167.701}.

\bibitem{PSSS13} Y.\ Peres, A.\ Sinclair, P.\ Sousi, A.\ Stauffer.
\emph{Mobile geometric graphs: detection, coverage and percolation.}
Probab.\ Theory Related Fields \textbf{156} (2013), 273--305.
\href{https://doi.org/10.1007/s00440-012-0428-1}{doi:10.1007/s00440-012-0428-1}.

\bibitem{SS19} V.\ Sidoravicius, A.\ Stauffer.
\emph{Multi-particle diffusion limited aggregation.}
Invent.\ Math.\ \textbf{218} (2019), 491--571.
\href{https://doi.org/10.1007/s00222-019-00890-5}{doi:10.1007/s00222-019-00890-5}.

\bibitem{S15} A.\ Stauffer.
\emph{Space-time percolation and detection by mobile nodes.}
Ann.\ Appl.\ Probab.\ \textbf{25} (2015), 2416--2461.
\href{https://doi.org/10.1214/14-AAP1052}{doi:10.1214/14-AAP1052}.

\end{thebibliography}
\end{document}